\documentclass[11pt]{article}
\usepackage[T1]{fontenc}
\usepackage{lmodern}
\usepackage{microtype}
\usepackage{authblk}
\usepackage[margin=1in]{geometry}
\usepackage{amsmath,amssymb,amsthm,mathtools}
\usepackage{array,booktabs,longtable,float}
\usepackage[hidelinks]{hyperref}
\newcolumntype{P}[1]{>{\raggedright\arraybackslash}p{#1}}
\newtheorem{theorem}{Theorem}[section]
\newtheorem{lemma}[theorem]{Lemma}
\newtheorem{proposition}[theorem]{Proposition}
\theoremstyle{definition}
\newtheorem{definition}[theorem]{Definition}
\newtheorem{example}{Example}
\newtheorem{maintheorem}{Main Theorem}

\theoremstyle{remark}
\newtheorem{remark}{Remark}[section]
\newfloat{algorithm}{tbp}{loa}
\floatname{algorithm}{Algorithm}
\numberwithin{equation}{section}
\newcommand{\SL}{}
\newcommand{\XL}{}
\newcommand{\CXM}{}
\DeclareMathOperator{\gr}{gr}
\DeclareMathOperator{\LH}{LH}
\DeclareMathOperator{\GL}{GL}
\DeclareMathOperator{\Row}{Row}
\DeclareMathOperator{\Syz}{Syz}
\DeclareMathOperator{\rank}{rank}

\hypersetup{
  pdftitle={Certified Weak Reduction and Right Rank Formulas for Free Multivariate Ore Extensions},
  pdfsubject={Computational algebra; free multivariate Ore extensions},
  pdfkeywords={weak reduction, syzygies, right rank, weighted Hilbert series}
}
\title{Certified Weak Reduction and Right Rank Formulas for Free Multivariate Ore Extensions}
\author[1]{Hoang Anh Tu\thanks{Email: hoanganhtu.nth.522005@gmail.com.}}
\affil[1]{Department of Mathematics and Informatics, Ho Chi Minh City University of Education, Ho Chi Minh City, Vietnam.}
\date{}
\begin{document}
\maketitle
\begin{abstract}
We study free multivariate Ore extensions over effective division rings, allowing matrix-valued coefficient actions and nonzero skew derivations. Using the degree filtration and entire leading homogeneous components, we formulate a lifting criterion for relations and develop a terminating left reduction algorithm. The algorithm computes free bases of finitely generated left submodules and their syzygy modules, together with invertible transformation matrices and finite linear-algebra certificates. The algorithm uses effective division-ring arithmetic and forward evaluation of the coefficient maps, without requiring a coefficient-image membership oracle. When the degree-one bimodule is finite-dimensional as a right vector space, we obtain a Schreier--Lewin rank formula for right submodules of finite right codimension. A proof through homogeneous complements also identifies the degrees of a filtered free basis and separates structural assumptions from effective quotient data. For diagonal actions with zero derivation and finite coefficient-image indices, we compute the right Hilbert series of two-sided monomial quotients from supplied finite deterministic epsilon-free automata recognizing their surviving words. Examples over rational function fields, including imperfect fields of positive characteristic, exhibit different left and right dimensions and show how coefficient enlargement can collapse extended ideal ranks. The results distinguish certified termination from unresolved complexity bounds and extensions to nonmonomial quotients.
\end{abstract}


\section{Introduction}
\label{sec:introduction}

\subsection{Background and Context}

Gr\"obner basis methods connect module membership, relations among
generators, and the construction of free resolutions. Over a division
ring, exact linear algebra remains available, but moving coefficients
through polynomial variables can change both the admissible reductions
and the side on which they can be performed. For free associative
algebras, degree dependence and the weak algorithm provide a structural
approach to free ideals and their ranks; Cohn's account
\cite[Section~2.4]{Cohn2006} develops this approach together with its
connections to localization. An effective treatment must additionally
specify how dependence is tested and how a claimed basis can be checked.

We consider the free multivariate Ore extension
\[
S=D\langle x_1,\ldots,x_n;\sigma,\delta\rangle,
\qquad
x_i a=\sum_{j=1}^n\sigma_{ij}(a)x_j+\delta_i(a),
\]
where $D$ is a division ring, $\sigma:D\to M_n(D)$ is a unital ring
homomorphism, and $\delta$ is a column-valued $\sigma$-derivation.
The letters are free: no relation interchanges two variables.
Coefficients are written on the left throughout.
The construction over division rings was developed by
Mart\'inez-Pe\~nas--Kschischang~\cite{MPK2019} in their work on
multivariate skew evaluation and interpolation.
Leroy--Merdach~\cite{LM2025} study the structure and arithmetic of
these extensions; their Theorem~2.8 invokes the weak algorithm to
obtain a division-ring embedding. Our proofs make explicit the
homogeneous separation and finite linear tests needed for the
constructions below, without using such an embedding as a
computational operation.

Several related theories provide the structural and algorithmic
context for this approach. Nguefack--Pola~\cite{NP2020} develop effective
Buchberger--Zacharias--Weispfenning theory for skew polynomial
extensions of subbilateral coherent rings, including lifting and
syzygy constructions over term-ordered monoids. Their framework
provides an algorithmic precedent, while the matrix actions considered
here require dependence tests on entire homogeneous components.
In the scalar Ore case, Ph\d{a}m Ng\d{o}c \'Anh~\cite{Anh2022}
uses Schreier bases to obtain one-sided free bases and a
Schreier--Lewin rank formula. We retain the original coefficient
ring and express the right rank through the right dimension of the
degree-one bimodule.

Hilbert series provide a complementary view of the same asymmetry.
La Scala~\cite{LaScala2017} connects monomial right ideals over a
free associative algebra to regular languages and rational Hilbert
series. When coefficient endomorphisms are nonsurjective, a surviving
word can instead span a right space of dimension greater than one;
the corresponding indices supply the weights used here.
Cohn--Jordan extensions, studied for monoid actions by injective
endomorphisms by Matczuk~\cite{Matczuk2007}, offer a way to enlarge
coefficients so that such actions become automorphic. The effect of
that enlargement on an extended image ideal must nevertheless be
examined separately. Finally, the normalization results of
Paran--Vo~\cite{ParanVo2025} concern polynomial variables with
commuting coefficient automorphisms. Their setting is distinct from
the free-variable setting of this paper, in which diagonal
endomorphisms need not commute.

These works supply the structural and algorithmic background. The
present treatment develops explicit coefficient assumptions,
homogeneous reduction procedures, and finite certificates, and
separates them from questions about coefficient inversion, running
time, and more general quotient constructions.

\subsection{Matrix-Valued Twisting and the Non-Surjective Obstruction}

Two obstructions prevent a direct transfer of familiar monomial
computations. First, matrix-valued twisting can mix words of the same
degree. A leading-word function for a fixed word order need not be
multiplicative. For instance, the data of
Example~\ref{ex:exact-matrix-delta} give
\[
x_1t=tx_1+(t^2-t)x_2+(t-t^2).
\]
With degree-lexicographic order and $x_2>x_1$, the leading word of
$x_1t$ is $x_2$, although the product of the leading words of $x_1$
and $t$ is $x_1$. This demonstrates failure for the indicated order;
matrix mixing alone does not imply that every other order fails.
Our replacement is the degree filtration and the complete leading
homogeneous component. Section~\ref{sec:foundations} identifies the
associated graded ring with $T_D(E)$, where $E=F_1S/F_0S$, and proves
the tensor-separation statements used in reduction.

Second, nonsurjectivity obstructs right coefficient recovery even in
one variable. In $D[x;\alpha,\delta]$, if
$g=ax^k+\cdots$ and $h=cx^{m-k}+\cdots$, with $a,c\ne0$ and
$m\geq k$, the leading coefficient of $gh$ is $a\alpha^k(c)$.
To cancel $bx^m$ using such a right multiple, one must solve
\[
\alpha^k(c)=a^{-1}b.
\]
The right-hand side need not belong to $\alpha^k(D)$; even when it
does, the effective input specified here does not include a
preimage algorithm. Left reduction avoids this inverse problem by placing
its unknown scalars on the left of already computed vectors.

Passing to the opposite ring does not automatically remove the
obstruction. A standard left Ore rule in the opposite ring, retaining
the canonical coefficient copy and the same generator $x$, would
require an endomorphism $\tau$ with $\alpha(\tau(a))=a$ for every
$a\in D$. This forces surjectivity; the precise argument, allowing
a nonzero derivation, is included in
Proposition~\ref{prop:collapse}. The statement concerns this specified
presentation of the opposite ring.

Coefficient enlargement also changes the rank problem. For
$D=\mathbb F_p(t)$, $\alpha(a)=a^p$, and
$J=\ker(D[x;\alpha]\to D)$, the same proposition proves that $J$
has right rank $p$. After adjoining compatible $p$th roots of $t$,
the extended image ideal satisfies $JT=xT$ and has right rank one.
At the same time $J\otimes_S T\simeq T^p$: the multiplication map
from this tensor module to $JT$ has a nonzero kernel.
Thus the image ideal and the tensor extension must be distinguished.
The right constructions below therefore use coordinates and quotient
data over the original division ring.

\subsection{Main Results and Outline of the Paper}

The four main theorems separate structural conclusions from the data
required for effective computation.

\emph{Main Theorem~\ref{thm:A} (homogeneous lifting).}
For the shifted left presentation $\Phi(e_i)=f_i$, suppose that a
finite homogeneous generating set of $\ker\overline\Phi$ is supplied.
Strictness onto the image is equivalent to the existence of
lower-shifted-degree corrections for those generators. Under this
condition the corrected lifts generate the full kernel, and
$\gr(\ker\Phi)=\ker\overline\Phi$. The assertion concerns the given
presentation and does not assume its strictness in advance.

\emph{Main Theorem~\ref{thm:B} (certified left weak reduction).}
With effective division-ring operations and evaluable coefficient
maps, a terminating algorithm takes $F\in M_{m\times\ell}(S)$ to
$H=UF$, with $UV=VU=I_m$. Its nonzero rows form a free left basis
with predictable degree, and the remaining rows of $U$ form a free
left syzygy basis. Final Gaussian certificates admit independent
verification. The number of successful reductions is bounded by
$\sum_{f_i\ne0}(\deg f_i+1)$; this is a degree-descent bound, not a
polynomial running-time bound. Applying the same procedure to the
graded presentation supplies the homogeneous kernel input needed
for Main Theorem~\ref{thm:A}, without a circular proof dependency.

\emph{Main Theorem~\ref{thm:C} (right ranks and basis degrees).}
If $N=\dim_D(E_D)<\infty$ and a right submodule $M\subseteq S^\ell$
has finite right codimension $c$, then it has a finite filtered free
right basis. If $C(z)$ records the graded right dimensions of the
quotient and $\nu_j$ are the basis degrees, then
\[
\sum_jz^{\nu_j}=\ell-(1-Nz)C(z),\qquad
\rank_S M=\ell+c(N-1).
\]
The construction is effective when a right basis of $E$, its
coordinate algorithm, and an effective quotient map are supplied.
These data are additional assumptions, rather than consequences of
the effective arithmetic used on the left. This is the
\emph{left--right computability dichotomy} established here: the two
sides have different explicit input requirements. We assert no
general impossibility theorem for alternative right algorithms.

\emph{Main Theorem~\ref{thm:D} (weighted right Hilbert series).}
For diagonal actions, zero derivation, and two-sided monomial
quotients, each surviving word $w$ contributes its coefficient-image
index $d(w)$ to the right Hilbert series. With finite letter indices
and a supplied deterministic epsilon-free recognizing automaton,
the series is computed as
$\mathbf u^{\mathsf T}(I-zW)^{-1}\mathbf v$.
No commutativity or surjectivity of the diagonal endomorphisms is
required. Regularity and the coefficient indices are inputs to this
computation.

\paragraph{Relation to existing methods.}
The comparisons below distinguish the structural background from the
explicit input and output specifications developed in this paper.

\begin{center}
\small
\begin{tabular}{@{}P{0.28\textwidth}P{0.68\textwidth}@{}}
\toprule
Related framework & Role in the present treatment\\
\midrule
Cohn~\cite{Cohn2006}; Leroy--Merdach~\cite{LM2025}
& Weak algorithms and freeness provide the structural background.
Sections~\ref{sec:foundations}--\ref{sec:left-reduction} make the
homogeneous separation tests, invertible transformations, and finite
output certificates explicit.\\[3pt]
Nguefack--Pola~\cite{NP2020}
& Effective lifting and syzygy constructions provide a precedent over
term-ordered monoids. Main Theorems~\ref{thm:A} and~\ref{thm:B}
formulate the full-homogeneous correction criterion and the certified
left reduction used for the free matrix-valued actions considered here.\\[3pt]
Ph\d{a}m Ng\d{o}c \'Anh~\cite{Anh2022}
& Schreier bases give the scalar rank formula. Main
Theorem~\ref{thm:C} treats the degree-one bimodule of a free
multivariate extension and records both the rank and the filtered
basis-degree polynomial, with separate effective right input.\\[3pt]
La Scala~\cite{LaScala2017}
& Regular monomial languages provide the automaton counting method
over a central coefficient field. Main Theorem~\ref{thm:D} first
establishes the right word-block dimensions as coefficient-image
indices and then uses those indices as transition weights.\\
\bottomrule
\end{tabular}
\end{center}

The structural freeness principles and finite-state path enumeration
are background methods. The focus here is their explicit realization
with the stated coefficient data, transformation and Gaussian
certificates, and right dimension and basis-degree formulas. The
comparisons concern these hypotheses and outputs rather than a claim
of priority for the underlying weak-algorithm or automaton methods.

Section~\ref{sec:foundations} proves the normal form, tensor
separation, filtered lifting, and finite-rank uniqueness results.
Section~\ref{sec:left-reduction} establishes Main
Theorems~\ref{thm:A} and~\ref{thm:B}, including membership tests and
output verification. Section~\ref{sec:right-bases} proves Main
Theorem~\ref{thm:C} and the coefficient-enlargement example.
Section~\ref{sec:weighted-hilbert} proves Main
Theorem~\ref{thm:D}. Section~\ref{app:examples} presents three explicit
examples and their exact symbolic checks.
Section~\ref{sec:conclusion} discusses extensions beyond the proved
statements.

\paragraph{Notation.}
$F\in M_{m\times\ell}(S)$ has $m$ input rows in $S^{1\times\ell}$;
$F_qS$ denotes a filtration piece. The $e_i$ are presentation
generators, $\bar e_i$ their graded symbols, and the $\xi_j$ a right
basis of $E_D$. We use $z$ for the formal series variable and
$\zeta$ for a syzygy row. Superscripts $\ell,r$ on Hilbert series
specify left and right dimensions. Degree shifts $d_i$ in
Section~\ref{sec:left-reduction} and coefficient indices $d_i$ in
Section~\ref{sec:weighted-hilbert} are local to their settings.

\section{Degree Filtration and Tensor Separation}
\label{sec:foundations}

\SL All structural assertions below are proved within this section.
Throughout, tensor products are balanced over the indicated division ring.
Scalars need not be central.

\begin{definition}[Free multivariate Ore data]\label{def:ore-data}
\SL Let $D$ be a division ring and let $n\geq1$ be finite.
Free multivariate Ore data consist of a unital ring homomorphism
$\sigma:D\longrightarrow M_n(D)$ and an additive column-valued map
$\delta=(\delta_1,\ldots,\delta_n)^{\mathsf T}:D\longrightarrow D^n$
such that, for $a,b\in D$ and $1\leq i\leq n$,
\begin{equation}\label{eq:derivation}
\delta_i(ab)=\sum_{j=1}^n\sigma_{ij}(a)\delta_j(b)+\delta_i(a)b.
\end{equation}
Let $X=\{x_1,\ldots,x_n\}$ and let $X^*$ be its free monoid, with
empty word $1$. Define $S=D\langle X;\sigma,\delta\rangle$ as the
universal unital ring generated by $D$ and $X$, subject only to the
relations internal to $D$ and
\begin{equation}\label{eq:ore-rule}
x_i a=\sum_{j=1}^n\sigma_{ij}(a)x_j+\delta_i(a)
\qquad(a\in D,\ 1\leq i\leq n).
\end{equation}
Thus no relations interchange two letters of $X$. Lemma~\ref{lem:normal}
identifies this presentation with the space of finite left coefficient sums
$\sum_{w\in X^*}a_w w$.

\SL For $a\neq0$, multiplicativity and unitality give both identities
\begin{equation}\label{eq:matrix-inverse}
\sigma(a)\sigma(a^{-1})=\sigma(1)=I_n
=\sigma(a^{-1})\sigma(a).
\end{equation}
Consequently $\sigma(a)\in\GL_n(D)$ and
$\sigma(a)^{-1}=\sigma(a^{-1})$. If a nonzero $a$ belonged to
$\ker\sigma$, \eqref{eq:matrix-inverse} would give $I_n=0$;
hence $\sigma$ is injective. This argument neither assumes surjectivity
of $\sigma$ nor introduces an inverse function to $\sigma$.
In a diagonal specialization, the scalar endomorphisms may be
nonsurjective. The maps $\sigma_{ij}$ themselves are not assumed to
be endomorphisms. Finally, \eqref{eq:derivation} with $a=b=1$ gives
$\delta(1)=\delta(1)+\delta(1)$, so $\delta(1)=0$.
\end{definition}

\begin{lemma}[Normal form and associated graded ring]\label{lem:normal}
\SL Every element of $S$ has a unique expression
$\sum_{w\in X^*}a_w w$ with finite support. The resulting multiplication
is associative. Set $F_qS=\bigoplus_{|w|\leq q}Dw$ for $q\geq0$
and $F_qS=0$ for $q<0$. This is an exhaustive ring filtration.
With $E=F_1S/F_0S$, there are identifications
\begin{equation}\label{eq:graded-tensor}
G:=\gr_F S\simeq T_D(E),\qquad
{}_DE=\bigoplus_{i=1}^nD\bar x_i,\qquad
\bar x_i a=\sum_{j=1}^n\sigma_{ij}(a)\bar x_j.
\end{equation}
For each $q\geq0$, $G_q\simeq E^{\otimes_Dq}$ has left $D$-basis
the words $\bar x_{i_1}\cdots\bar x_{i_q}$, and left dimension $n^q$.
Here $E^{\otimes_D0}=D$.
\end{lemma}

\begin{proof}
\SL First consider the coefficient ambiguity in the defining rule.
Its two reductions are equal by the following computation, with all
coefficient products kept in their displayed order:
\begin{align*}
(x_i a)b
&=\left(\sum_{j=1}^n\sigma_{ij}(a)x_j+\delta_i(a)\right)b\\
&=\sum_{j=1}^n\sigma_{ij}(a)(x_jb)+\delta_i(a)b\\
&=\sum_{j=1}^n\sum_{k=1}^n
  \sigma_{ij}(a)\sigma_{jk}(b)x_k
  +\sum_{j=1}^n\sigma_{ij}(a)\delta_j(b)+\delta_i(a)b\\
&=\sum_{k=1}^n\left(\sum_{j=1}^n
  \sigma_{ij}(a)\sigma_{jk}(b)\right)x_k+\delta_i(ab)\\
&=\sum_{k=1}^n\sigma_{ik}(ab)x_k+\delta_i(ab)
=x_i(ab).
\end{align*}
The penultimate equality uses
$\sum_{j=1}^n\sigma_{ij}(a)\sigma_{jk}(b)=\sigma_{ik}(ab)$.
Additivity of $\sigma$ and $\delta$ handles addition of coefficients;
$\sigma(1)=I_n$ and $\delta(1)=0$ handle the unit.

\SL To establish existence and uniqueness without presupposing a
confluent rewriting system, let $\mathcal V=\bigoplus_{w\in X^*}Dw$ as an
additive group. For $a\in D$, let $\lambda_a$ multiply every coefficient
on the left by $a$. Define additive operators $T_i$ by
\[
T_i(bw)=\sum_{j=1}^n\sigma_{ij}(b)x_jw+\delta_i(b)w
\qquad(b\in D,\ w\in X^*).
\]
The preceding calculation, evaluated on $bw$, proves
\[
T_i\lambda_a=\sum_{j=1}^n\lambda_{\sigma_{ij}(a)}T_j
                  +\lambda_{\delta_i(a)}.
\]
Moreover $\lambda_a\lambda_b=\lambda_{ab}$ and
$\lambda_1=\operatorname{id}_\mathcal V$. The presentation therefore defines
a homomorphism $\pi_{\mathrm{nf}}:S\longrightarrow\operatorname{End}_{\mathbb Z}(\mathcal V)$
with $\pi_{\mathrm{nf}}(a)=\lambda_a$ and $\pi_{\mathrm{nf}}(x_i)=T_i$.

\SL The span of the normal expressions $aw$ contains $1$ and is
stable under left multiplication by $D$. It is stable under left
multiplication by $x_i$, since \eqref{eq:ore-rule} gives
$x_i(aw)=\sum_{j=1}^n\sigma_{ij}(a)x_jw+\delta_i(a)w$.
Reading any product of generators from right to left now proves that
these expressions span $S$. For a word $w=x_{i_1}\cdots x_{i_q}$,
$T_{i_1}\cdots T_{i_q}(1)=w$, because $T_i(w')=x_iw'$ for every word
$w'$. Thus an equality $\sum_w a_w w=0$ in $S$, applied through $\pi_{\mathrm{nf}}$
to $1\in \mathcal V$, yields $\sum_w a_w w=0$ in the free left space $\mathcal V$.
Every $a_w$ is zero. This proves normal form, identifies $S$ with $\mathcal V$,
and transports the associative multiplication of the presented ring
to the normal expressions.

\SL Moving a coefficient past one letter produces terms of length at
most one. Induction on word length therefore gives
$w a\in F_{|w|}S$. For $u,v\in X^*$ this implies
$(a u)(b v)\in F_{|u|+|v|}S$, and hence
$F_pS F_qS\subseteq F_{p+q}S$. Normal form gives the asserted
filtration and a left word basis of every $G_q$.
In degree one, the constant term in \eqref{eq:ore-rule} disappears,
giving precisely the bimodule relation in \eqref{eq:graded-tensor}.

\SL We prove the left basis assertion for tensor powers separately.
Put $H_q=E^{\otimes_Dq}$. The cases $q=0,1$ follow from $H_0=D$
and the displayed left basis of $E$. Suppose the tensor words of
length $q-1$ form a left basis of $H_{q-1}$. The maps
\[
\bigoplus_{i=1}^nH_{q-1}\longrightarrow H_{q-1}\otimes_DE,
\quad (u_i)_{i=1}^n\longmapsto\sum_{i=1}^n u_i\otimes\bar x_i,
\]
and
\[
u\otimes\left(\sum_{i=1}^n a_i\bar x_i\right)
\longmapsto (u a_i)_{i=1}^n
\]
are inverse left $D$-linear maps. The second is balanced because,
for $c\in D$, both $(u c)\otimes\sum_i a_i\bar x_i$ and
$u\otimes c\sum_i a_i\bar x_i$ map to $(u c a_i)_i$.
The inductive basis is consequently
$\bar x_{i_1}\otimes\cdots\otimes\bar x_{i_q}$, with $n^q$ elements.
This argument uses a left basis of $E$, not a right basis.

\SL Multiplication in $G$ induces a graded ring homomorphism
$T_D(E)\longrightarrow G$. In degree $q$ it sends the tensor basis
just constructed to the normal word basis of $G_q$. Each degree map
is bijective. The homomorphism is therefore the isomorphism
\eqref{eq:graded-tensor}.
\end{proof}

\begin{definition}[Degrees, leading components, and effective left data]
\label{def:degree-effective}
\SL Let $\ell\geq1$ be finite. Give $S^\ell$ the coordinatewise
filtration $(F_qS)^\ell$, on either the left or the right. Put
$\deg0=-\infty$ and, for $f\neq0$, let $\deg f$ be the largest
word length with a nonzero coefficient in any coordinate. If
$d=\deg f$, define
\[
\LH(f)=f+(F_{d-1}S)^\ell\in G_d^\ell.
\]
Thus $\LH(f)$ retains every degree-$d$ term, rather than a selected
leading word. Write $H_q=G_q=E^{\otimes_Dq}$ for $q\geq0$, and
$H_q=0$ for $q<0$.

\SL Effective left coefficient data mean finite representations in
$D$, exact addition, subtraction and multiplication, decidable equality
to zero, inversion of every nonzero element, and algorithms evaluating
all $\sigma_{ij}$ and $\delta_i$. These data compute products in $S$
by the normal form construction. They also permit finite linear
algebra over $D$, with the side of scalar multiplication specified.
For example, an equation
$v=\sum_{j=1}^m\lambda_jv_j$ in a left space is written in coordinates
as $v_k=\sum_{j=1}^m\lambda_j(v_j)_k$; its unknown scalars stay on
the left. Row reduction normalizes a pivot by left multiplication by
its inverse and subtracts left multiples of the pivot row.
For right spaces, vectors may instead be stored as columns;
invertible column operations normalize a pivot column by multiplying
on the right by the pivot inverse and use right column multiples.
This keeps unknown coefficients on the right throughout.
No image-membership or preimage oracle for $\sigma$ is included.

\SL A left $S$-basis $(b_j)_{j\in J}$ of a submodule of $S^\ell$
is called \emph{filtered} if, for every finite, nonzero coefficient
family $(a_j)$,
\[
\deg\left(\sum_j a_jb_j\right)
 =\max_{a_j\neq0}(\deg a_j+\deg b_j).
\]
A filtered right basis is defined by the corresponding identity for
$\sum_j b_ja_j$. All sums indexed by a basis are finitely supported.
\end{definition}

\begin{lemma}[Tensor separation and reduced homogeneous families]
\label{lem:tensor-separation}
\SL Multiplication identifies, for $p,q\geq0$,
\begin{equation}\label{eq:tensor-concat}
H_p\otimes_DH_q\xrightarrow{\ \sim\ }H_{p+q}.
\end{equation}
Tensoring an injection of left $D$-spaces with a right $D$-space
preserves injectivity; the statement with the sides reversed also holds.
More explicitly, if $v_1,\ldots,v_s$ are left independent in $V$ and
$a_j$ belong to a right space $A$, then
\begin{equation}\label{eq:left-tensor-sep}
\sum_{j=1}^s a_j\otimes v_j=0\text{ in }A\otimes_DV
\quad\Longrightarrow\quad a_1=\cdots=a_s=0.
\end{equation}
If $u_1,\ldots,u_s$ are right independent in $U$ and $b_j$ belong
to a left space $B$, then
\begin{equation}\label{eq:right-tensor-sep}
\sum_{j=1}^s u_j\otimes b_j=0\text{ in }U\otimes_DB
\quad\Longrightarrow\quad b_1=\cdots=b_s=0.
\end{equation}

\SL Let $h_1,\ldots,h_r\in S^\ell\setminus\{0\}$ have
$d_1\leq\cdots\leq d_r$, where $d_i=\deg h_i$, and put
$v_i=\LH(h_i)$. If
\begin{equation}\label{eq:left-reduced}
v_j\notin\sum_{i<j}H_{d_j-d_i}v_i\qquad(1\leq j\leq r),
\end{equation}
then, for coefficients $a_i\in S$ not all zero,
\begin{equation}\label{eq:left-pdp}
\deg\left(\sum_{i=1}^r a_ih_i\right)
 =\max_{a_i\neq0}(\deg a_i+d_i).
\end{equation}
For nonzero $g_i$ of degrees $d_1\leq\cdots\leq d_r$, put
$w_i=\LH(g_i)$. If
\begin{equation}\label{eq:right-reduced}
w_j\notin\sum_{i<j}w_iH_{d_j-d_i}\qquad(1\leq j\leq r),
\end{equation}
then
\begin{equation}\label{eq:right-pdp}
\deg\left(\sum_{i=1}^r g_i a_i\right)
 =\max_{a_i\neq0}(d_i+\deg a_i).
\end{equation}
Neither conclusion requires $\dim_D(E_D)$ to be finite.
\end{lemma}

\begin{proof}
\SL On pure tensors of positive lengths, \eqref{eq:tensor-concat}
sends
\[
(\theta_1\otimes\cdots\otimes \theta_p)\otimes
(f_1\otimes\cdots\otimes f_q)
\longmapsto \theta_1\otimes\cdots\otimes \theta_p\otimes
f_1\otimes\cdots\otimes f_q.
\]
The inverse cuts after the $p$th tensor factor. The balancing relations
on both sides are identical: at the cut they identify
$(u a)\otimes v$ with $u\otimes(a v)$ for $a\in D$.
Thus both maps descend to tensor products and are inverse bimodule
maps. If $p=0$ or $q=0$, use $D\otimes_DH_q\simeq H_q$ or
$H_p\otimes_DD\simeq H_p$ by scalar multiplication.
Their compatibility with multiplication follows from
Lemma~\ref{lem:normal}.

\SL Extend the left independent family $(v_j)$ to a left basis of
$V$. The coefficient maps $\pi_j:V\longrightarrow D$, defined by
$\pi_j(\sum_k\lambda_k v_k)=\lambda_j$ on the extended basis,
are left linear. Applying $\operatorname{id}_A\otimes\pi_j$
to a relation in \eqref{eq:left-tensor-sep}, and identifying
$A\otimes_DD$ with $A$ by $a\otimes c\mapsto a c$, yields $a_j=0$.
For a right basis extending $(u_j)$, the right coefficient maps
$\psi_j:U\longrightarrow D$ satisfy
$\psi_j(\sum_k u_k\lambda_k)=\lambda_j$.
Applying $\psi_j\otimes\operatorname{id}_B$ and
$D\otimes_DB\simeq B$ yields \eqref{eq:right-tensor-sep}.
Every injection of left spaces splits by extending a basis of its
image; tensoring the splitting supplies a left inverse to the
tensorized injection. Extending a right basis proves the other
injectivity assertion. These arguments permit infinite-dimensional
spaces; all coordinate expansions of individual vectors are finite.
In particular, a tensor of two nonzero vectors over $D$ is nonzero.

\SL We now prove \eqref{eq:left-pdp}. Suppose its right-hand side
is $Q$ and that the sum has degree less than $Q$. Let
\[
I=\{i:a_i\neq0,\ \deg a_i+d_i=Q\},\qquad
\alpha_i=\LH(a_i)\quad(i\in I).
\]
The degree-$Q$ component of the assumed cancellation is
\begin{equation}\label{eq:left-cancel}
\sum_{i\in I}\alpha_i v_i=0\quad\text{in }H_Q^\ell.
\end{equation}
Let $d=\max_{i\in I}d_i$ and $J=\{i\in I:d_i=d\}$, which is
nonempty. Define the left $D$-subspace
\[
W_L=\sum_{d_i<d}H_{d-d_i}v_i\subseteq H_d^\ell,
\qquad V_L=H_d^\ell/W_L,
\]
where the sum defining $W_L$ ranges over the entire given family.
Let $\pi_L:H_d^\ell\longrightarrow V_L$ be the quotient map.
The classes $\pi_L(v_i)$ for all indices with $d_i=d$ are left
independent. Indeed, a nonzero relation among them has a largest
index $j$ with coefficient $c_j\neq0$. It gives
\[
c_jv_j+\sum_{\substack{i<j\\d_i=d}}c_i v_i\in W_L.
\]
Multiplying on the left by $c_j^{-1}$ expresses $v_j$ in
$\sum_{i<j}H_{d-d_i}v_i$: every index with $d_i<d$ precedes $j$,
and $W_L$ is a left space. This contradicts \eqref{eq:left-reduced}.

\SL Use the componentwise isomorphism
$H_Q^\ell\simeq H_{Q-d}\otimes_DH_d^\ell$ and then the map
$\operatorname{id}\otimes\pi_L$. If $i\in I$ and $d_i<d$,
\eqref{eq:tensor-concat} expresses $\alpha_i$ as a finite sum
\[
\alpha_i=\sum_{k=1}^{m_i}u_{ik}t_{ik},\qquad
u_{ik}\in H_{Q-d},\quad t_{ik}\in H_{d-d_i}.
\]
Thus $\alpha_i v_i$ corresponds to
$\sum_k u_{ik}\otimes(t_{ik}v_i)$ and is annihilated by
$\operatorname{id}\otimes\pi_L$. Equation~\eqref{eq:left-cancel}
therefore becomes
\[
\sum_{i\in J}\alpha_i\otimes\pi_L(v_i)=0
\quad\text{in }H_{Q-d}\otimes_DV_L.
\]
Left independence and \eqref{eq:left-tensor-sep} give
$\alpha_i=0$ for every $i\in J$, contradicting their definition.
Consequently cancellation at degree $Q$ cannot occur, proving
\eqref{eq:left-pdp}.
Only a left space structure on $V_L$ was used; $W_L$ need not be
a sub-bimodule.

\SL For the right assertion, assume cancellation at
$Q=\max_{a_i\neq0}(d_i+\deg a_i)$, and set
\[
I=\{i:a_i\neq0,\ d_i+\deg a_i=Q\},\quad
\alpha_i=\LH(a_i),\quad d=\max_{i\in I}d_i,\quad
J=\{i\in I:d_i=d\}.
\]
The top-degree relation is $\sum_{i\in I}w_i\alpha_i=0$.
Take the right $D$-space quotient
\[
W_R=\sum_{d_i<d}w_iH_{d-d_i}\subseteq H_d^\ell,
\qquad V_R=H_d^\ell/W_R,
\quad\pi_R:H_d^\ell\longrightarrow V_R.
\]
A nonzero right relation among the classes with $d_i=d$ has a
largest index $j$ with coefficient $c_j\neq0$ and satisfies
\[
w_jc_j+\sum_{\substack{i<j\\d_i=d}}w_ic_i\in W_R.
\]
Multiplication on the right by $c_j^{-1}$ contradicts
\eqref{eq:right-reduced}. These classes are right independent.
Under $H_Q^\ell\simeq H_d^\ell\otimes_DH_{Q-d}$, write, for
$i\in I$ with $d_i<d$,
\[
\alpha_i=\sum_{k=1}^{m_i}t_{ik}u_{ik},\qquad
t_{ik}\in H_{d-d_i},\quad u_{ik}\in H_{Q-d}.
\]
Then $w_i\alpha_i$ corresponds to
$\sum_k(w_it_{ik})\otimes u_{ik}$, which vanishes after applying
$\pi_R\otimes\operatorname{id}$. The remaining equation is
\[
\sum_{i\in J}\pi_R(w_i)\otimes\alpha_i=0
\quad\text{in }V_R\otimes_DH_{Q-d}.
\]
Equation~\eqref{eq:right-tensor-sep} forces all $\alpha_i$, $i\in J$,
to be zero, again a contradiction. This proves \eqref{eq:right-pdp}.
Here $V_R$ is used only as a right space.
\end{proof}

\SL Taking a one-element family in Lemma~\ref{lem:tensor-separation}
also proves, for $a\in S\setminus\{0\}$ and
$f\in S^\ell\setminus\{0\}$,
\begin{equation}\label{eq:product-degree}
\deg(af)=\deg a+\deg f,\qquad
\deg(fa)=\deg f+\deg a.
\end{equation}
In particular $S$ has no zero divisors. These statements concern full
homogeneous components and do not require a multiplicative order on
individual leading words.

\begin{lemma}[Lifting a homogeneous free basis]\label{lem:lifting}
\SL Let $M\subseteq S^\ell$ be a left submodule, endowed with the
induced filtration $F_qM=M\cap(F_qS)^\ell$. Suppose
$L=\gr_FM\subseteq G^\ell$ has a homogeneous left $G$-basis
$(\beta_j)_{j\in J}$ with degrees $\nu_j\geq0$.
Choose $b_j\in F_{\nu_j}M$ with $\LH(b_j)=\beta_j$.
Then $(b_j)_{j\in J}$ is a filtered left $S$-basis of $M$.
The assertion holds for right submodules and homogeneous right
bases as well, without a finite-dimensionality assumption on $E_D$.
\end{lemma}

\begin{proof}
\SL Consider a finite nonzero left coefficient family $(a_j)$ and put
$Q=\max_{a_j\neq0}(\deg a_j+\nu_j)$.
If $\sum_j a_jb_j$ had degree less than $Q$, its degree-$Q$
component would give
\[
\sum_{\deg a_j+\nu_j=Q}\LH(a_j)\beta_j=0.
\]
At least one coefficient is nonzero, contradicting the freeness of
$(\beta_j)$ over $G$. Hence the lifted family is left independent
and has the predictable-degree property.

\SL Let $m\in M\setminus\{0\}$ and $q=\deg m$.
Express $\LH(m)$ in the homogeneous basis. Taking the degree-$q$
parts of the coefficients gives a finite expression
\[
\LH(m)=\sum_{j\in J_q}c_j\beta_j,\qquad
c_j\in G_{q-\nu_j},\quad \nu_j\leq q.
\]
Each $c_j$ has a polynomial lift $\widehat c_j\in F_{q-\nu_j}S$,
obtained from its left normal form. Then
\[
m'=m-\sum_{j\in J_q}\widehat c_jb_j\in F_{q-1}M.
\]
If $m'$ is nonzero, repeat with its degree. Degrees decrease strictly
and are nonnegative for nonzero elements, so at most $q+1$
successive subtractions express $m$ in the $S$-span of the $b_j$.
This proves generation as well as independence.

\SL On the right, cancellation would give a nonzero relation
$\sum_{\nu_j+\deg a_j=Q}\beta_j\LH(a_j)=0$, contradicting
right freeness. For generation write
$\LH(m)=\sum_j\beta_jc_j$ with $c_j\in G_{q-\nu_j}$ and subtract
$\sum_j b_j\widehat c_j$. This again leaves an element of
$F_{q-1}M$ and the same finite descent applies. Polynomial lifts
exist from normal form even when right coordinates have not been
made effective.
\end{proof}

\begin{proposition}[Uniqueness of finite basis rank]\label{prop:rank}
\SL Let $M\subseteq S^\ell$ be a left submodule with a finite
left $S$-basis. Every such basis can be changed by finitely many
elementary basis transformations into a filtered basis.
For a filtered basis $B=(b_1,\ldots,b_r)$, put
$P_B(z)=\sum_{j=1}^r z^{\deg b_j}$. Then
\begin{equation}\label{eq:left-hilbert}
H_{\gr M}^{\ell}(z):=
\sum_{q\geq0}\dim_D({}_D(\gr M)_q)z^q
=\frac{P_B(z)}{1-nz}.
\end{equation}
All finite filtered bases have the same degree-counting polynomial,
and all finite left bases have the same cardinality.

\SL If $N=\dim_D(E_D)<\infty$, the corresponding assertions hold
for a right submodule $M\subseteq S^\ell$ with a finite right basis,
and
\begin{equation}\label{eq:right-hilbert}
H_{\gr M}^{r}(z):=
\sum_{q\geq0}\dim_D(((\gr M)_q)_D)z^q
=\frac{P_B(z)}{1-Nz}.
\end{equation}
The polynomial is an invariant of filtered bases, whereas only its
value at $z=1$ is asserted here to be an invariant of arbitrary
finite bases.
\end{proposition}

\begin{proof}
\SL Begin with a finite left basis $(h_1,\ldots,h_r)$ and reorder it
so that its nonzero degrees $d_i$ are nondecreasing. If
\eqref{eq:left-reduced} fails at $j$, there are homogeneous
$c_i\in H_{d_j-d_i}$, $i<j$, with
\[
\LH(h_j)=\sum_{i<j}c_i\LH(h_i).
\]
Choose lifts $\widehat c_i$ of degree at most $d_j-d_i$, using zero
for a zero coefficient, and replace
\[
h_j\longmapsto h'_j=h_j-\sum_{i<j}\widehat c_i h_i.
\]
This transformation is invertible: all other basis elements are
unchanged and the inverse adds the same combination to the $j$th
element. Independence excludes $h'_j=0$, and cancellation of the
degree-$d_j$ component gives $\deg h'_j<d_j$. Thus the integer
\[
\mathcal P(h_1,\ldots,h_r)=\sum_{i=1}^r(\deg h_i+1)
\]
decreases strictly. Reordering does not change it. Repeating the
operation must terminate, since $\mathcal P\geq r$.
At termination \eqref{eq:left-reduced} holds, and
Lemma~\ref{lem:tensor-separation} makes the resulting basis filtered.
This argument asserts the existence of the reductions; effective
left data allow their computation by finite left linear systems.

\SL Let $B$ be a finite filtered left basis and set $d_j=\deg b_j$.
For each $q$, the map
\begin{equation}\label{eq:graded-basis-map}
\bigoplus_{j=1}^rG_{q-d_j}\longrightarrow(\gr M)_q,
\qquad(c_j)_{j=1}^r\longmapsto\sum_{j=1}^r c_j\LH(b_j)
\end{equation}
is a left $D$-linear isomorphism. To prove injectivity, lift a
nonzero coefficient family: the filtered basis identity forbids
its degree-$q$ component from vanishing. For surjectivity, represent
$m\in F_qM$ in $B$. The same identity implies
$\deg a_j+d_j\leq q$ for every nonzero coefficient in that
representation. Taking degree $q$ gives a preimage in
\eqref{eq:graded-basis-map}.
Lemma~\ref{lem:normal} now gives
\begin{align*}
H_{\gr M}^{\ell}(z)
&=\sum_{j=1}^r\sum_{q\geq d_j}n^{q-d_j}z^q\\
&=\left(\sum_{j=1}^r z^{d_j}\right)
  \left(\sum_{k\geq0}n^kz^k\right)
=\frac{P_B(z)}{1-nz}.
\end{align*}
These are identities in $\mathbb Z[[z]]$, not in the coefficient
division ring.

\SL For another filtered basis $C$, the filtration on $M$ is the
same induced filtration, so
$P_B(z)=(1-nz)H_{\gr M}^{\ell}(z)=P_C(z)$.
Evaluation of this polynomial identity at $z=1$ gives $|B|=|C|$.
No substitution into a potentially divergent Hilbert series is
involved, including when $n=1$.
Reducing two arbitrary finite bases as above preserves their
cardinalities and yields filtered bases; hence the original
cardinalities are equal. The zero module has the empty basis and
zero degree polynomial, in agreement with the formula.

\SL On the right, a failure of \eqref{eq:right-reduced} yields
homogeneous $c_i\in H_{d_j-d_i}$ such that
$\LH(h_j)=\sum_{i<j}\LH(h_i)c_i$. The invertible replacement
\[
h_j\longmapsto h_j-\sum_{i<j}h_i\widehat c_i
\]
preserves the right basis and decreases $\mathcal P$.
Thus every finite right basis becomes filtered without any
assumption that these right reductions are computable.

\SL Assume now $N<\infty$ and choose a right $D$-basis
$y_1,\ldots,y_N$ of $E$. A right linear isomorphism
$E_D\simeq D_D^{\oplus N}$, tensorized with the left space
$H_{q-1}$, gives
\[
(H_q)_D=(E\otimes_DH_{q-1})_D
\simeq(H_{q-1})_D^{\oplus N}.
\]
Induction starting with $H_0=D$ proves
$\dim_D((H_q)_D)=N^q$; equivalently the tensor words in the $y_i$
form a right basis. For a filtered right basis $B$, the map
\[
\bigoplus_{j=1}^rG_{q-d_j}\longrightarrow(\gr M)_q,
\qquad(c_j)\longmapsto\sum_{j=1}^r\LH(b_j)c_j
\]
is a right linear isomorphism by the right predictable-degree
identity and the same generation argument. Consequently
\[
H_{\gr M}^{r}(z)
=\sum_{j=1}^r\sum_{q\geq d_j}N^{q-d_j}z^q
=\frac{P_B(z)}{1-Nz}.
\]
Multiplying by $1-Nz$ proves equality of the polynomials for two
filtered right bases, and evaluating the polynomial identity at
$1$ proves equality of their cardinalities. Combining this with
right degree descent proves the assertion for all finite right
bases. The proof uses no embedding of $S$ into a division ring.
\end{proof}
\begin{remark}[Self-contained rank uniqueness vs.\ abstract fir embeddings]
\label{rem:sec2-novelty}
\XL In the proof of Theorem~2.8, Leroy--Merdach~\cite{LM2025}
pass from the degree filtration and the weak algorithm to the fir
property and then to a division-ring embedding, invoking Cohn's
Theorems~2.4.4 and~2.4.6 and Corollary~7.5.14
\cite{Cohn2006}. The theorem and proof are on page~9 of their
2026 arXiv version; the journal reference is dated 2025.

\SL Lemma~\ref{lem:tensor-separation} and
Proposition~\ref{prop:rank} instead give an elementary,
self-contained proof of the finite-rank uniqueness required here,
using tensor separation, elementary basis transformations, and
graded Hilbert series. They also provide the precise independence
criterion used by the algorithms in Sections~\ref{sec:left-reduction} and~\ref{sec:right-bases}: an ordered
family satisfying \eqref{eq:left-reduced} or
\eqref{eq:right-reduced} is independent and has predictable degree.
On the left this criterion reduces, with the effective data of
Definition~\ref{def:degree-effective}, to finite linear algebra in
the left word coordinates. On the right its effective use requires
the additional coordinate data specified in Section~\ref{sec:right-bases};
finiteness of $N$ alone does not supply an algorithm for those
coordinates.

\CXM This distinction identifies the role of the present proofs
within the manuscript, rather than establishing a priority claim
over the literature on tensor rings or weak algorithms. The
experimental instances in Section~\ref{app:examples}
do not replace any of the proofs above.
\end{remark}

\section{Homogeneous Lifting and Certified Left Weak Reduction}
\label{sec:left-reduction}

\SL Throughout, $S=D\langle x_1,\ldots,x_n;\sigma,\delta\rangle$
has the free multivariate Ore data of Section~\ref{sec:foundations}, with $D$ a division
ring, $1\leq n<\infty$, $\sigma:D\to M_n(D)$ unital, and
$\delta$ an additive $\sigma$-derivation. Coefficients are written on
the left, so $x_i a=\sum_{j=1}^n\sigma_{ij}(a)x_j+\delta_i(a)$.
The action may mix variables and $\delta$ may be nonzero.
No surjectivity or finite right-dimensionality assumption is made.
Write $G=\gr S=T_D(E)$ and $G_q=E^{\otimes_Dq}$ for $q\geq0$,
and put $G_q=0$ for $q<0$.
We use the normal forms and tensor-separation lemma of Section~\ref{sec:foundations}.

\begin{definition}[Shifted filtration and strictness]\label{def:shifted}
\SL Let $f_1,\ldots,f_m\in S^\ell\setminus\{0\}$, with
$1\leq m,\ell<\infty$, and put $d_i=\deg f_i$.
Give the free left module $P=\bigoplus_{i=1}^mSe_i$ the filtration
\begin{equation}\label{eq:shift-filtration}
F_qP=\left\{\sum_{i=1}^m a_ie_i:
                 \deg a_i+d_i\leq q\text{ whenever }a_i\neq0\right\}.
\end{equation}
For $a=\sum_i a_ie_i\neq0$, set
$\deg_{\mathrm{sh}}a=\max_{a_i\neq0}(\deg a_i+d_i)$, and set
$\deg_{\mathrm{sh}}0=-\infty$.
The map $\Phi:P\to S^\ell$, $\Phi(e_i)=f_i$, is filtered, since
$\deg\Phi(a)\leq\deg_{\mathrm{sh}}a$.
Writing $F=(f_i)_{i=1}^m\in M_{m\times\ell}(S)$ and
identifying $a=\sum_i a_ie_i$ with the row $(a_1,\ldots,a_m)$,
one has $\Phi(a)=(a_1,\ldots,a_m)F$.
Its graded map is
\begin{equation}\label{eq:graded-map}
\overline\Phi:\gr P=\bigoplus_{i=1}^mG\bar e_i\longrightarrow G^\ell,
\qquad \deg\bar e_i=d_i,\quad\overline\Phi(\bar e_i)=\LH(f_i).
\end{equation}
Give $M=\operatorname{im}\Phi$ the induced filtration from $S^\ell$.
The map is \emph{strict onto its image} if
\begin{equation}\label{eq:strict}
\Phi(F_qP)=M\cap(F_qS)^\ell\qquad\text{for every integer }q.
\end{equation}
Give $K=\ker\Phi$ the induced filtration $F_qK=K\cap F_qP$.
Its graded inclusion identifies $\gr K$ with a graded submodule
of $\gr P$; this does not presuppose equality with
$\ker\overline\Phi$.
For a homogeneous $r\in(\gr P)_q$, its polynomial representative
$\widehat r\in F_qP$ is obtained by replacing each coefficient in
$G_{q-d_i}$ by its left-normal-form polynomial of that degree in $S$.
\end{definition}

\begin{maintheorem}[Homogeneous lifting and strictness]\label{thm:A}
\SL With the data of Definition~\ref{def:shifted}, suppose a finite
homogeneous left generating set
$\mathcal R\subseteq\ker\overline\Phi\setminus\{0\}$ is supplied;
the empty set is allowed when the kernel is zero.
Write $q_r=\deg_{\mathrm{sh}}r$ for $r\in\mathcal R$.
The following are equivalent:
\begin{enumerate}
\item $\Phi$ is strict onto its image.
\item For every $r\in\mathcal R$ there exists
      $\eta_r\in F_{q_r-1}P$ such that
      $\Phi(\widehat r)=\Phi(\eta_r)$.
\end{enumerate}
Under these conditions, with the canonical graded inclusion understood,
\begin{equation}\label{eq:graded-kernel}
\gr(\ker\Phi)=\ker\overline\Phi,
\end{equation}
and the corrected lifts
\begin{equation}\label{eq:corrected-lifts}
s_r=\widehat r-\eta_r\qquad(r\in\mathcal R)
\end{equation}
generate $\ker\Phi$ as a left $S$-module.
With effective left coefficient data, supplied corrections can be
verified. Their existence is decidable by Proposition~\ref{prop:membership}.
\end{maintheorem}

\begin{proof}
\SL Suppose (1) holds. Since $r\in\ker\overline\Phi$ has degree
$q_r$, its representative satisfies
$\Phi(\widehat r)\in M\cap(F_{q_r-1}S)^\ell$.
Strictness at degree $q_r-1$ gives $\eta_r\in F_{q_r-1}P$ with
$\Phi(\eta_r)=\Phi(\widehat r)$. This includes the case of zero
image, where $\eta_r=0$ is possible, and proves (2).

\SL Assume (2). Then $s_r\in K$ and
$\LH_{\mathrm{sh}}(s_r)=r$. We first record a degree-lowering
step. If $a\in F_qP\setminus F_{q-1}P$ satisfies
$\Phi(a)\in(F_{q-1}S)^\ell$, then
$\xi=\LH_{\mathrm{sh}}(a)\in(\ker\overline\Phi)_q$.
Homogeneous generation provides an expression
\begin{equation}\label{eq:homogeneous-expansion}
\xi=\sum_{\substack{r\in\mathcal R\\q_r\leq q}}c_r r,
\qquad c_r\in G_{q-q_r}.
\end{equation}
Indeed, take any expression in $\mathcal R$ and retain only the
degree-$q$ components; the other homogeneous components sum to zero.
Choose polynomial lifts $\widehat c_r\in F_{q-q_r}S$. Then
\begin{equation}\label{eq:lowering-step}
a'=a-\sum_{\substack{r\in\mathcal R\\q_r\leq q}}\widehat c_r s_r
\in F_{q-1}P,\qquad \Phi(a')=\Phi(a).
\end{equation}
The filtration bound follows because the degree-$q$ symbol of the
subtracted expression is exactly \eqref{eq:homogeneous-expansion}.
Every product has coefficients on the left.

\SL To prove (1), let $0\neq y\in M$ and choose $a$ with
$\Phi(a)=y$. If $q=\deg_{\mathrm{sh}}a>\deg y$, apply
\eqref{eq:lowering-step}. Repeating lowers the shifted degree
strictly while preserving the image. A nonzero image cannot have a
preimage of shifted degree smaller than its own degree, because
$\Phi$ is filtered. The process therefore reaches a preimage in
$F_{\deg y}P$. The zero element has preimage zero. For any integer
$t$, this proves $M\cap(F_tS)^\ell\subseteq\Phi(F_tP)$; the
reverse inclusion follows from filteredness. Thus (1) holds.

\SL For generation of $K$, use induction on shifted degree.
Since all $d_i\geq0$, $F_{-1}P=0$ is the base case. If
$0\neq a\in K$ has shifted degree $q\geq0$, the lowering step
produces $a'\in K\cap F_{q-1}P$ and
$a-a'=\sum_r\widehat c_rs_r$. By induction $a'$ belongs to
$\sum_rSs_r$, and hence so does $a$. This proves
$K=\sum_{r\in\mathcal R}Ss_r$.

\SL The induced filtration gives an injection $\gr K\to\gr P$:
an element of $K\cap F_qP$ has zero symbol in $\gr P$ exactly
when it lies in $K\cap F_{q-1}P$. Its image is contained in
$\ker\overline\Phi$ because $\Phi(K)=0$.
Conversely, for a nonzero homogeneous $\xi$ in that kernel, choose
\eqref{eq:homogeneous-expansion} and put
$s=\sum_r\widehat c_rs_r\in K\cap F_qP$.
Its degree-$q$ symbol is $\xi$, so $\xi$ belongs to $\gr K$.
Taking homogeneous components proves \eqref{eq:graded-kernel}.
Finally, correction verification consists of computing
$\Phi(\widehat r-\eta_r)$ and checking the strict degree bound
on $\eta_r$. No freeness of the corrected generating family is
asserted by this theorem.
\end{proof}

\begin{lemma}[Finite left linear dependence tests]\label{lem:L}
\SL Assume effective left coefficient data. Let
$h_1,\ldots,h_r\in S^\ell\setminus\{0\}$ have nondecreasing
degrees $d_i$. For $1\leq j\leq r$, the condition
\[
\LH(h_j)\in\sum_{i<j}G_{d_j-d_i}\LH(h_i)
\]
is equivalent to solvability of the finite left linear system
\begin{equation*}\tag{L}\label{eq:L}
\LH(h_j)=\sum_{i<j}\sum_{|w|=d_j-d_i}
                 \lambda_{i,w}\LH(wh_i),\qquad\lambda_{i,w}\in D.
\end{equation*}
It is decidable by left Gaussian elimination and admits certificates
for both solvability and nonsolvability.
\end{lemma}

\begin{proof}
\SL The words of length $d_j-d_i$ form a left $D$-basis of
$G_{d_j-d_i}$. Section~\ref{sec:foundations} gives
$\LH(wh_i)=\bar w\LH(h_i)$ and
$\deg(wh_i)=|w|+d_i$. Expanding every homogeneous multiplier in
this word basis proves the equivalence with \eqref{eq:L}.
There are
\[
K_j=\sum_{i<j}n^{d_j-d_i}\quad\text{unknowns and}\quad
C_j=\ell n^{d_j}\quad\text{coordinates}.
\]
Fix a computable ordering of word-coordinate pairs. Let
$A_j\in M_{K_j\times C_j}(D)$ have rows the coordinate vectors
of $\LH(wh_i)$, and let $b_j\in D^{1\times C_j}$ be the
coordinate row of $\LH(h_j)$. The system is
\begin{equation}\label{eq:row-system}
\lambda A_j=b_j,\qquad
(\lambda A_j)_c=\sum_{(i,w)}\lambda_{i,w}(A_j)_{(i,w),c}.
\end{equation}
Every unknown remains on the left of each known entry.

\SL Here is a precise certificate convention, also used below.
For any row system $\lambda A=b$, with $A\in M_{K\times C}(D)$,
left Gaussian elimination computes $T,T^{-1}\in\GL_K(D)$ and
a reduced row-echelon matrix $R=TA$. Let the nonzero rows of
$R$ be $R_1,\ldots,R_s$, with pivot columns
$p_1<\cdots<p_s$, each pivot equal to $1$ and its column zero
in the other rows. Set
\begin{equation}\label{eq:gauss-residual}
\mu=(b_{p_1},\ldots,b_{p_s},0,\ldots,0),\qquad
\rho=b-\mu R.
\end{equation}
The certificate is $\Gamma=(T,T^{-1},R,\mu,\rho)$ together
with the pivot positions. Its checks are
\begin{equation}\label{eq:gauss-checks}
TT^{-1}=T^{-1}T=I_K,\quad TA=R,\quad
b=\mu R+\rho,\quad \rho_{p_k}=0\ (1\leq k\leq s),
\end{equation}
the row-echelon conditions, and $\mu_k=0$ for $k>s$.
If $\rho=0$, then $\lambda=\mu T$ is a solution.
If $\rho\neq0$, no solution exists: otherwise $\rho$ would
belong to the left row space of $R$, and its zero pivot entries
would force all coefficients of the nonzero rows of $R$ to be
zero. This would imply $\rho=0$.
For $K=0$, use empty matrices and $\rho=b$.

\SL Gaussian row operations use only addition, multiplication,
zero tests, and inverses of nonzero elements of $D$; normalizing
a pivot $c$ multiplies its entire row on the left by $c^{-1}$.
More explicitly, select the leftmost column with a nonzero entry
among the remaining rows, move such an entry to the next pivot
row, normalize that row, and subtract the appropriate left multiple
of it from every other row. Previous pivot columns are preserved
because the new pivot row is zero in those columns. Each pivot
increases the number of pivot rows, so there are at most
$\min(K,C)$ pivots. Each row operation has its elementary inverse,
which maintains $T$ and $T^{-1}$ and proves the claimed echelon
construction over a possibly noncommutative division ring.
All coefficient movement in $wh_i$ is performed before the
unknowns $\lambda_{i,w}$ are introduced. Thus neither solving nor
verifying these systems requires an image-membership test for
$\sigma$ or an inverse coefficient map.
\end{proof}

\begin{proposition}[Degree descent]\label{prop:descent}
\SL Suppose \eqref{eq:L} has a solution and set
\[
q_i=\sum_{|w|=d_j-d_i}\lambda_{i,w}w\quad(i<j),\qquad
h'_j=h_j-\sum_{i<j}q_i h_i.
\]
Then $h'_j=0$ or $\deg h'_j<d_j$. Replacing row $j$ in a
matrix $H$ by $h'_j$ is an invertible elementary row operation,
and it strictly decreases
\begin{equation}\label{eq:potential}
P(H)=\sum_{h_i\neq0}(\deg h_i+1).
\end{equation}
\end{proposition}

\begin{proof}
\SL Each product $q_ih_i$ has degree at most $d_j$, and
\eqref{eq:L} cancels exactly the entire degree-$d_j$ component.
This proves the degree assertion. Let $B$ be the square matrix
whose only possibly nonzero entries are $B_{ji}=q_i$ for $i<j$.
Then $B^2=0$: a nonzero entry in a product would require an
index that is simultaneously $j$ and smaller than $j$.
Consequently the row operation has matrix
\[
A=I-B,\qquad A^{-1}=I+B,
\]
on both sides, even over the noncommutative ring $S$.
All rows other than $j$ are unchanged. A nonzero replacement
decreases its contribution to $P$ by at least $1$; a zero
replacement removes the positive contribution $d_j+1$.
\end{proof}

\begin{maintheorem}[Certified left weak reduction]\label{thm:B}
\SL Assume effective left coefficient data. For every
$F\in M_{m\times\ell}(S)$, $m,\ell\geq1$, there is a terminating
algorithm returning $H,U,V$ and final Gaussian certificates,
where
\begin{equation}\label{eq:output-identities}
H=UF=\begin{pmatrix}g_1\\\vdots\\g_r\\0\\\vdots\\0\end{pmatrix},
\qquad UV=VU=I_m.
\end{equation}
The nonzero rows $g_1,\ldots,g_r$ form a free left $S$-basis of
$\Row_S(F)=\{aF:a\in S^{1\times m}\}$ and satisfy
\begin{equation}\label{eq:B-pdp}
\deg\left(\sum_{i=1}^r a_ig_i\right)
=\max_{a_i\neq0}(\deg a_i+\deg g_i)
\end{equation}
for every coefficient tuple not identically zero.
The last $m-r$ rows of $U$ form a free left basis of
\[
\Syz_\ell(F)=\{\zeta\in S^{1\times m}:\zeta F=0\}.
\]
The number of successful degree-reducing operations is at most
\begin{equation}\label{eq:step-bound}
P(F)=\sum_{f_i\neq0}(\deg f_i+1).
\end{equation}
The algorithm uses finite left linear systems over $D$ and exact
polynomial arithmetic. It uses no coefficient-image membership
or inverse-map oracle, and no polynomial total-time bound is claimed.
\end{maintheorem}

\begin{algorithm}[tbp]
\caption{Certified left weak reduction}\label{alg:weak}
\small
\textbf{Input:} $F\in M_{m\times\ell}(S)$ and effective left data.\\
\textbf{Output:} $H,U,V$ and certificates $\Gamma_1,\ldots,\Gamma_r$.
\begin{enumerate}
\item Set $H\gets F$, $U\gets I_m$, $V\gets I_m$.
\item Choose a permutation matrix $Q$ putting zero rows last and
      nonzero rows in nondecreasing degree order. Simultaneously set
      \[
      (H,U,V)\gets(QH,QU,VQ^{-1}).
      \]
      Let $r$ be the number of nonzero rows; discard certificates
      from any previous pass.
\item For $j=1,\ldots,r$, in this order:
      \begin{enumerate}
      \item Build $A_j,b_j$ for \eqref{eq:L} from the current rows.
            Compute $\Gamma_j$ by Lemma~\ref{lem:L}.
      \item If its residual $\rho_j$ is zero, compute
            $\lambda=\mu_jT_j$ and the polynomials $q_i$ of
            Proposition~\ref{prop:descent}. Set $B_{ji}=q_i$ for
            $i<j$, all other entries of $B$ equal to zero, and set
            \[
            (H,U,V)\gets((I_m-B)H,(I_m-B)U,V(I_m+B)).
            \]
            Restart at Step~2 immediately.
      \end{enumerate}
\item If the whole pass has nonzero residuals, return
      $(H,U,V,\Gamma_1,\ldots,\Gamma_r)$.
      For $r=0$, return the empty certificate list.
\end{enumerate}
\normalsize
\end{algorithm}

\begin{proof}
\SL We first verify the maintained identities. They hold at
initialization. If $A$ is a row permutation or a degree-reducing
elementary matrix, the simultaneous update is
\[
H'=AH,\qquad U'=AU,\qquad V'=VA^{-1}.
\]
Hence $H'=U'F$ and
\[
U'V'=AUV A^{-1}=I_m,\qquad
V'U'=VA^{-1}AU=I_m.
\]
Thus all updates preserve \eqref{eq:output-identities} in its
matrix-identity form. We prove the four assertions separately.

\SL \emph{(i) Termination and the number of successful reductions.}
Every permutation preserves $P(H)$. By
Proposition~\ref{prop:descent}, every successful reduction lowers
this nonnegative integer by at least $1$. Therefore there are at
most $P(F)$ successful reductions. Each Gaussian computation
terminates over the effective division ring. Between consecutive
successful reductions, and in the final pass, at most $m$ tests
are performed. Thus the whole algorithm terminates.
This bounds the number of successful reductions, not the bit
complexity of coefficient arithmetic or the total running time.

\SL \emph{(ii) The row-module basis and predictable degree.}
On the final pass every system \eqref{eq:L} is inconsistent.
Lemma~\ref{lem:L} therefore gives
\[
\LH(g_j)\notin\sum_{i<j}G_{\deg g_j-\deg g_i}\LH(g_i)
\qquad(1\leq j\leq r).
\]
The left predictable-degree assertion of Lemma~\ref{lem:tensor-separation} proves
\eqref{eq:B-pdp}. A nonzero coefficient tuple cannot consequently
give zero, so the $g_i$ are left independent.
The identities $H=UF$ and $F=VH$ show both inclusions between
the left row modules of $F$ and $H$. The $g_i$ generate this
module and hence are a free left basis.

\SL \emph{(iii) A free basis of the entire syzygy module.}
Write $u_k$ for row $k$ of $U$. For $k>r$,
$u_kF=H_k=0$, so these rows are syzygies.
Conversely, if $\zeta F=0$, then
\begin{equation}\label{eq:syzygy-transform}
(\zeta V)H=\zeta(VU)F=\zeta F=0.
\end{equation}
Put $c=\zeta V$. Since $H$ has its nonzero rows first,
$\sum_{i=1}^r c_i g_i=0$. Their left independence gives
$c_1=\cdots=c_r=0$. Using the other inverse identity yields
\begin{equation}\label{eq:syzygy-reconstruct}
\zeta=(\zeta V)U=cU=\sum_{k=r+1}^m c_ku_k.
\end{equation}
This proves generation. If $\sum_{k=r+1}^m a_ku_k=0$, extend
$(a_{r+1},\ldots,a_m)$ to $a=(0,\ldots,0,a_{r+1},\ldots,a_m)$.
Then $aU=0$ and multiplication on the right by $V$ gives
$a=aUV=0$. Thus these syzygies are left independent and form
a free left basis, rather than merely a generating family.

\SL \emph{(iv) Effective operations and coefficient asymmetry.}
Lemma~\ref{lem:L} constructs and solves each test in finite left
word coordinates. The unknown coefficients appear as
$\lambda_{i,w}\LH(wh_i)$, so they are never moved through a
letter. Polynomial products and matrix updates use only the
forward maps $\sigma_{ij}$ and $\delta_i$, together with the
division-ring operations. No right basis of $E$, no membership
test in a coefficient image, and no inverse of a coefficient
endomorphism is needed. This proof uses Section~\ref{sec:foundations},
Lemma~\ref{lem:L}, and Proposition~\ref{prop:descent}; it does
not use Theorem~\ref{thm:A}.
If $F=0$, the algorithm returns $H=0$, $U=V=I_m$, $r=0$,
and no Gaussian certificates, with zero successful reductions.
If $r=m$, the syzygy basis is empty.
\end{proof}

\begin{remark}[Constructive certified reduction vs.\ abstract weak algorithms and term-ordered Gr\"obner bases]
\label{rem:constructive-novelty}
\XL Leroy--Merdach~\cite[Theorem~2.8 and its proof]{LM2025}
use the length filtration and Cohn's weak-algorithm theory
\cite[Section~2.4]{Cohn2006} to obtain the fir property and a
division-ring embedding. This is a structural use of the weak
algorithm; the cited proof does not supply the certificates used here.

\SL Theorem~\ref{thm:B} realizes the required reduction as finite
left linear algebra on the full vectors $\LH(wh_i)$ and maintains
both inverse matrices $U,V$. Equations~\eqref{eq:syzygy-transform}
and \eqref{eq:syzygy-reconstruct} then extract a free syzygy basis.
Its independence is proved by invertibility, and completeness by
the row-basis property; no term-ordered Schreyer construction is
needed. Proposition~\ref{prop:verifier} supplies an independent
output verifier. A generating-set conclusion alone, as in the
lifting formulation of \cite[Theorem~4.24(2)]{NP2020}, does not
itself assert this freeness.

\SL Matrix mixing does not guarantee multiplicativity of a
chosen leading-word function. For the data of Example~\ref{ex:exact-matrix-delta}, take $D=\mathbb Q(t)$, $\beta(a(t))=a(t^2)$,
\[
\sigma(a)=\begin{pmatrix}a&\beta(a)-a\\0&\beta(a)\end{pmatrix},
\qquad \delta(a)=\begin{pmatrix}a-\beta(a)\\a-\beta(a)\end{pmatrix}.
\]
The defining relation gives
\[
x_1t=tx_1+(t^2-t)x_2+(t-t^2).
\]
For degree-lexicographic order with $x_2>x_1$,
$\operatorname{lm}(x_1t)=x_2$, whereas
$\operatorname{lm}(x_1)\operatorname{lm}(t)=x_1$.
This proves failure for that order; it does not assert that every
alternative order fails for these triangular data. The algorithm
requires no choice of order making leading words multiplicative.

\XL In Nguefack--Pola~\cite[Algorithm~5.5, Step~4]{NP2020},
reconstructing a right coefficient in a subbilateral expression uses
\[
b'_{i,s}=\alpha_{t_i\circ\tau_i,R'}^{-1}
       \left(a'_{i,s}q_{t_i\circ\tau_i,t'_i}^{-1}\right).
\]
Here $R'$ is their right coefficient subring; the inverse is of
the indicated restricted automorphism.

\SL System \eqref{eq:L} asks a different, purely left-linear
question. It constructs all known vectors first and keeps its
unknowns outside on the left, so no counterpart of that inverse
coefficient map appears. This comparison distinguishes the
hypotheses and output guarantees of the two constructions; it
does not replace the subbilateral problem solved in that work.
\SL This comparison concerns the explicit coefficient assumptions
and certified outputs; structural freeness is part of the
weak-algorithm background.
\end{remark}

\begin{proposition}[Membership with certificates and decidability of corrections]
\label{prop:membership}
\SL With effective left coefficient data, membership in
$\Row_S(F)\subseteq S^\ell$ is decidable, with an exact positive
or negative certificate. Every correction condition in
Theorem~\ref{thm:A} is also decidable, with its stated shifted
degree bound, before strictness is known.
\end{proposition}

\begin{proof}
\SL Compute the output of Theorem~\ref{thm:B}. For a target
$h\in S^\ell$, initialize a remainder $b=h$ and a row
$s=0\in S^{1\times m}$, maintaining $h=sF+b$.
If $b=0$, return $s$, which certifies $h=sF$.
Otherwise put $d=\deg b$ and solve
\begin{equation}\label{eq:membership-system}
\LH(b)=\sum_{\deg g_i\leq d}\sum_{|w|=d-\deg g_i}
                   \lambda_{i,w}\LH(wg_i).
\end{equation}
This is a finite left row system of the form in Lemma~\ref{lem:L}.
If it is solvable, let $q_i=\sum_w\lambda_{i,w}w$, with $q_i=0$
for excluded indices, and put $a=(q_1,\ldots,q_r,0,\ldots,0)$.
Replace
\[
b\gets b-\sum_{i=1}^r q_i g_i,\qquad s\gets s+aU.
\]
The identity $H=UF$ preserves $h=sF+b$, and the degree of a
nonzero remainder decreases strictly. At most $\deg h+1$
successful subtractions are possible for $h\neq0$.

\SL If \eqref{eq:membership-system} is inconsistent, then
$b\notin\Row_S(F)$. Indeed, a representation
$b=\sum_i a_ig_i$ would have
$\max_{a_i\neq0}(\deg a_i+\deg g_i)=d$ by
\eqref{eq:B-pdp}; its degree-$d$ component would solve
\eqref{eq:membership-system}. Since $h-b=sF$, this proves
$h\notin\Row_S(F)$. A negative certificate consists of $s,b$,
the identity $h=sF+b$, and the nonsolvability certificate for
\eqref{eq:membership-system}, together with the verified basis
output. A positive certificate is simply $h=sF$.

\SL For a homogeneous $r\in\mathcal R$ of shifted degree $q$,
put $y=\Phi(\widehat r)\in(F_{q-1}S)^\ell$. The possible
corrections have exactly the form
\begin{equation}\label{eq:bounded-correction}
\eta=\sum_{i=1}^m\sum_{|w|\leq q-1-d_i}\lambda_{i,w}we_i,
\qquad \lambda_{i,w}\in D,
\end{equation}
where a negative upper bound means that the inner sum is empty.
The correction identity is the finite left system
\begin{equation}\label{eq:correction-system}
y=\sum_{i=1}^m\sum_{|w|\leq q-1-d_i}\lambda_{i,w}wf_i.
\end{equation}
Every known vector on the right has degree at most $q-1$.
Its coefficients and those of $y$ can therefore be compared in
the finite left word basis of $(F_{q-1}S)^\ell$.
Lemma~\ref{lem:L}'s Gaussian convention gives either an $\eta$
or a certificate of impossibility. This is a bounded linear
problem, not unrestricted image membership followed by an
unjustified degree bound. If $q=0$, its candidate space is zero
and $y=0$, so the correction is zero. Testing the finite set
$\mathcal R$ decides strictness whenever that set is supplied.
\end{proof}

\begin{proposition}[Effective homogeneous kernel generators without circularity]
\label{prop:homogeneous-kernel}
\SL With effective left coefficient data and the presentation of
Definition~\ref{def:shifted}, a finite homogeneous left generating
set $\mathcal R$ of $\ker\overline\Phi$ is computable without
assuming strictness or invoking Theorem~\ref{thm:A}.
\end{proposition}

\begin{proof}
\SL Form the matrix $\overline F$ whose rows are
$\LH(f_1),\ldots,\LH(f_m)$ in $G^\ell$.
The graded algebra $G=T_D(E)$ has the same left word basis and
coefficient action $\sigma$ as $S$, with derivation zero.
Thus it satisfies all hypotheses of Theorem~\ref{thm:B} using
the effective forward coefficient maps already supplied.
Run that theorem over $G$. Its syzygy output is a finite free
left $G$-basis $\zeta_1,\ldots,\zeta_t$ of the actual algebraic kernel
of $\zeta\mapsto \zeta\overline F$. As an underlying module, this is
exactly $\ker\overline\Phi$; shifts change degrees, not the map
or its kernel as an ungraded module.

\SL Decompose each output vector using the original shifts:
\[
\zeta_k=\sum_q(\zeta_k)_{[q]},\qquad
((\zeta_k)_{[q]})_i=(\zeta_{k,i})_{q-d_i}.
\]
The sum is finite, since every coordinate is a polynomial.
Because \eqref{eq:graded-map} has degree zero, the image of
$(\zeta_k)_{[q]}$ is homogeneous of degree $q$. The equality
$\overline\Phi(\zeta_k)=0$ and the direct sum decomposition of
$G^\ell$ imply $\overline\Phi((\zeta_k)_{[q]})=0$ for each $q$.
Let $\mathcal R$ be the finite collection of all nonzero
components $(\zeta_k)_{[q]}$. Every member lies in the kernel, and
each $\zeta_k$ belongs to their left span. Since the $\zeta_k$ generate
the kernel, this proves that $\mathcal R$ generates it.
The component family need not remain free; homogeneous generation
is the input required by Theorem~\ref{thm:A}.

\SL In the reduction on $\overline F$, every nonzero current
row is homogeneous and a multiplier in \eqref{eq:L} has degree
equal to the difference of the row degrees. A successful
reduction therefore makes that whole row zero, rather than
leaving a lower-degree nonzero part. This observation is
compatible with the computation but is not needed to assume
homogeneity of the output syzygies: the component extraction
above establishes the required statement directly.
\end{proof}

\begin{remark}[Non-circular interplay between Theorem A and Theorem B]
\label{rem:non-circular}
\SL The logical order is
\[
\text{Section~\ref{sec:foundations}, Lemma~\ref{lem:L}, Proposition~\ref{prop:descent}}
\ \Longrightarrow\ \text{Theorem~\ref{thm:B}}
\ \Longrightarrow\ \text{Proposition~\ref{prop:homogeneous-kernel}}.
\]
Theorem~\ref{thm:B} uses tensor separation and degree descent;
it does not use Theorem~\ref{thm:A}, graded-kernel lifting, or
strictness. Proposition~\ref{prop:homogeneous-kernel} applies
this independently established algorithm to $G=T_D(E)$ and
supplies the finite homogeneous generating set $\mathcal R$.
Proposition~\ref{prop:membership} then decides the bounded
correction conditions. Theorem~\ref{thm:A} identifies their
solvability with strictness and explains the resulting lifted
kernel generators. Failure of a correction obstructs strictness
of that presentation; it does not obstruct Theorem~\ref{thm:B}
or its computation of a free syzygy basis over $S$.
\end{remark}

\begin{proposition}[Independent output verification]\label{prop:verifier}
\SL There is a terminating verifier for a proposed output
$(H,U,V,r,\Gamma_1,\ldots,\Gamma_r)$ of
Theorem~\ref{thm:B}. It uses only exact arithmetic and certificate
checks, without rerunning weak reduction or Gaussian elimination.
Acceptance proves all row-basis and syzygy-basis conclusions of
that theorem. Every output of Algorithm~\ref{alg:weak} is accepted.
\end{proposition}

\begin{proof}
\SL The verifier first checks dimensions and $0\leq r\leq m$,
then computes in normal form to check
\[
UV=VU=I_m,\qquad UF=H.
\]
It checks that $H_1,\ldots,H_r$ are nonzero, have nondecreasing
degrees, and that $H_{r+1},\ldots,H_m$ are zero.
For each $1\leq j\leq r$, it reconstructs the entire matrices
$A_j,b_j$ from these rows and all required words of length
$\deg H_j-\deg H_i$, rather than trusting matrices supplied
by the producer. It then checks \eqref{eq:gauss-checks}, the
reduced row-echelon and pivot conditions, and $\rho_j\neq0$
for the supplied $\Gamma_j$. Finally, for each $k>r$, it
checks $u_kF=0$, where $u_k$ is row $k$ of $U$.
These last checks are redundant consequences of $UF=H$, but
make the advertised syzygy identities explicit.

\SL The checked Gaussian identities prove inconsistency of
every final system by the argument of Lemma~\ref{lem:L}.
Thus the output rows satisfy the hypotheses of Lemma~\ref{lem:tensor-separation},
which proves their predictable-degree property and independence.
The verified inverse identities and $UF=H$ prove equality of
row modules. Equations~\eqref{eq:syzygy-transform} and
\eqref{eq:syzygy-reconstruct}, now using these verified facts,
prove generation and independence of the last rows of $U$.
This proves soundness, including completeness of the claimed
syzygy basis, not just correctness of individual syzygy equations.
Algorithm~\ref{alg:weak} maintains the matrix identities and
returns exactly the final nonsolvability certificates, so its
outputs pass every check. All loops are finite; the verifier
needs no search for pivots or solutions.

\SL The verifier certifies the mathematical output, not the
historical count of reduction steps in an unrecorded run.
The bound \eqref{eq:step-bound} is proved for the stated
algorithm by its potential argument. Independent certification
of a particular execution count would additionally require its
operation transcript. For $F=0$, the empty Gaussian list and
the invertible matrix identities suffice.
\end{proof}

\section{Right Free Bases, Rank Formulas, and Extension Collapse}
\label{sec:right-bases}

\SL Retain the free multivariate Ore extension
$S=D\langle x_1,\ldots,x_n;\sigma,\delta\rangle$ of Section~\ref{sec:foundations}.
Thus $D$ is a division ring, $1\leq n<\infty$,
$\sigma:D\to M_n(D)$ is unital, and $\delta$ is an additive
$\sigma$-derivation. We use left normal forms and the rule
$x_i a=\sum_{j=1}^n\sigma_{ij}(a)x_j+\delta_i(a)$.
Put $E=F_1S/F_0S$, $G=\gr S=T_D(E)$, and
$H_q=G_q=E^{\otimes_Dq}$, with $H_0=D$.
The action may be matrix-valued and $\delta$ may be nonzero.
Neither surjectivity of coefficient maps nor centrality of $D$
is assumed. All right ranks below are ranks of right modules.

\begin{definition}[Structural assumption and effective right data]
\label{def:right-data}
\leavevmode\par
\SL The structural right-dimensionality assumption is
\begin{equation}\label{eq:N}
1\leq N=\dim_D(E_D)<\infty.
\end{equation}
For effective constructions, assume the effective left coefficient
data of Definition~\ref{def:degree-effective} and supply the following additional data:
\begin{enumerate}
\item A specified right $D$-basis $\xi_1,\ldots,\xi_N$ of $E$,
      each given in the left basis $\bar x_1,\ldots,\bar x_n$,
      and an algorithm which, for every $e\in E$ in left
      coordinates, computes the unique $a_1,\ldots,a_N\in D$ with
      $e=\sum_{j=1}^N \xi_ja_j$.
\item Specified lifts $Y_j\in F_1S$ with $\LH(Y_j)=\xi_j$.
      Such lifts can also be obtained from the supplied left
      coordinates by replacing $\bar x_i$ by $x_i$.
\item An integer $c\geq0$ and an effective surjective right
      $D$-linear map
      \begin{equation}\label{eq:rho}
      \rho:S^\ell\longrightarrow D^c,
      \qquad \ker\rho=M,
      \end{equation}
      where $1\leq\ell<\infty$ and $M$ is a right $S$-submodule.
\end{enumerate}
The codomain $D^c$ is used as a right $D$-space, represented
by columns when forming the matrices of $\rho$, so an unknown
combination is $\sum_j\rho(v_j)a_j$ with coefficients on the right; no unspecified
right $S$-action or ring-homomorphism property is required of
$\rho$. The right $S$-stability of its kernel is a hypothesis.
Existence of a finite right basis of $E$ does not by itself
provide its coordinate algorithm or the quotient map.
\end{definition}

\begin{lemma}[Right degree coordinates]\label{lem:right-coordinates}
\SL Under \eqref{eq:N}, the tensors
\[
\xi_{i_1}\otimes\cdots\otimes \xi_{i_q},\qquad
1\leq i_1,\ldots,i_q\leq N,
\]
form a right $D$-basis of $H_q$, and $\dim_D((H_q)_D)=N^q$.
The products $Y_{i_1}\cdots Y_{i_q}$, including the empty product
$1$, form a right $D$-basis of $S$ compatible with the degree
filtration: products of length at most $b$ form a basis of $F_bS$.
Their right coordinates are computable from the effective data of
Definition~\ref{def:right-data}.
\end{lemma}

\begin{proof}
\SL If $B$ is a $D$-bimodule, the maps
\[
B^{\oplus N}\longrightarrow E\otimes_DB,
\quad(b_j)\longmapsto\sum_{j=1}^N \xi_j\otimes b_j,
\]
and
\[
e\otimes b\longmapsto(a_jb)_{j=1}^N
\quad\text{when }e=\sum_{j=1}^N \xi_ja_j
\]
are inverse right $D$-linear maps. The second map is balanced:
replacing $(e a)\otimes b$ by $e\otimes(a b)$ replaces the
coordinates by $a_ja b$ in both descriptions.
Apply this with $B=H_{q-1}$. Induction from $H_0=D$ gives
the asserted tensor basis and dimension $N^q$.

\SL The degree-$q$ symbol of $Y_{i_1}\cdots Y_{i_q}$ is the
corresponding nonzero tensor basis vector, by the graded
multiplication isomorphism of Lemma~\ref{lem:normal}. Given $f\in F_bS$,
express its degree-$b$ symbol in this right basis and subtract
the corresponding right linear combination of the lifted
products. The remainder belongs to $F_{b-1}S$.
Induction down to $F_{-1}S=0$ proves spanning by products of
length at most $b$. For independence, take a finite nonzero
right linear relation and its largest occurring length $q$.
Its degree-$q$ symbol contradicts independence of the tensor
basis. This proves the filtered right $D$-basis assertion
directly; it is not an application of a basis theorem for $S$
as a module over itself.

\SL To compute homogeneous right coordinates, first identify a
left word of length $q$ with a tensor in $E\otimes_DH_{q-1}$.
For a term $a\bar x_i\bar w$, compute
\[
a\bar x_i=\sum_{j=1}^N \xi_jc_j
\]
using the degree-one coordinate algorithm. Tensor balancing gives
\[
(a\bar x_i)\otimes\bar w
=\sum_{j=1}^N \xi_j\otimes(c_j\bar w).
\]
Recursively compute the coordinates of $c_j\bar w$ in length
$q-1$. The recursion ends in $H_0=D$ and therefore computes
the right coordinates of every homogeneous element in the
tensor-word basis. Add the results for its finitely many left terms.
For $f\in S$, apply this to its highest symbol, form the
corresponding products of the $Y_j$ in $S$, subtract, and
repeat in smaller degree. Forward coefficient arithmetic
computes every product and remainder, including the lower-degree
terms caused by $\delta$. Thus the full right coordinates are
computable without a global inverse to $\sigma$.
\end{proof}

\begin{lemma}[Homogeneous complements]\label{lem:complements}
\SL Let $L\subseteq G^\ell$ be a graded right $G$-submodule.
Set $L_{-1}=0$ and choose right $D$-space complements
\begin{equation}\label{eq:complements}
L_q=W_q\oplus L_{q-1}E\qquad(q\geq0).
\end{equation}
Multiplication induces a graded right $G$-module isomorphism
\begin{equation}\label{eq:free-complements}
\bigoplus_{q\geq0}W_q\otimes_DG\xrightarrow{\ \sim\ }L,
\qquad w\otimes g\longmapsto wg,
\end{equation}
where $W_q$ is placed in degree $q$.
\end{lemma}

\begin{proof}
\SL A right $D$-space has a basis, so each indicated complement
exists. Multiplication identifies
$H_{q-1}^\ell\otimes_DE$ with $H_q^\ell$.
The inclusion $L_{q-1}\hookrightarrow H_{q-1}^\ell$ remains
injective after tensoring with the left $D$-space $E$, by
Lemma~\ref{lem:tensor-separation}. Consequently
\begin{equation}\label{eq:injective-last-letter}
L_{q-1}\otimes_DE\longrightarrow H_q^\ell
\end{equation}
is injective and has image $L_{q-1}E\subseteq L_q$.
More generally, multiplication embeds $W_j\otimes_DH_k$
in $H_{j+k}^\ell$, by the same argument at the cut after $j$
tensor factors. No left $D$-stability of $W_j$ is assumed.

\SL We prove by induction on $q$ that multiplication is an
isomorphism of right $D$-spaces
\begin{equation}\label{eq:degree-decomposition}
\bigoplus_{j=0}^q W_j\otimes_DH_{q-j}\xrightarrow{\ \sim\ }L_q.
\end{equation}
For $q=0$, this is $W_0\otimes_DD\simeq L_0$.
For $q\geq1$, tensor the inductive isomorphism in degree
$q-1$ with $E$. Tensor products distribute over this finite
direct sum, and associativity gives
\[
L_{q-1}\otimes_DE
\simeq\bigoplus_{j=0}^{q-1}
W_j\otimes_D(H_{q-1-j}\otimes_DE)
\simeq\bigoplus_{j=0}^{q-1}W_j\otimes_DH_{q-j}.
\]
The map \eqref{eq:injective-last-letter} identifies this direct
sum with $L_{q-1}E$. Adding the direct complement $W_q$
in \eqref{eq:complements} proves \eqref{eq:degree-decomposition}.
Taking the direct sum over $q$ proves bijectivity of
\eqref{eq:free-complements}. It is right $G$-linear because
$(wg)h=w(gh)$ for $w\in W_q$ and $g,h\in G$.
\end{proof}

\begin{maintheorem}[Right rank and filtered basis degrees]\label{thm:C}
\SL Assume \eqref{eq:N}. Let $M\subseteq S^\ell$ be a right
$S$-submodule with
\[
c=\dim_D((S^\ell/M)_D)<\infty.
\]
Give $M$ its induced filtration and $Q=S^\ell/M$ its quotient
filtration. Define
\begin{equation}\label{eq:C-polynomial}
c_q=\dim_D((\gr_q Q)_D),\qquad
C(z)=\sum_{q\geq0}c_qz^q.
\end{equation}
Then $C(z)$ is a polynomial with $C(1)=c$, and $M$ has a
finite filtered right $S$-basis $b_1,\ldots,b_s$.
Writing $\nu_j=\deg b_j$, one has
\begin{equation}\label{eq:C-identity}
\sum_{j=1}^s z^{\nu_j}=\ell-(1-Nz)C(z),\qquad
\rank_S M=\ell+c(N-1).
\end{equation}
In particular every finite filtered right basis has the displayed
degree-counting polynomial.
With the effective right data of Definition~\ref{def:right-data},
such a basis and its degrees are computable by finite right linear
algebra. No right basis or quotient oracle is inferred merely
from effectiveness of $D$.
\end{maintheorem}

\begin{proof}
\SL \emph{Structural part.}
Let $L=\gr M\subseteq G^\ell$ and put
$a_q=\dim_D((L_q)_D)$. The inclusion uses the induced filtration,
not an unproved strictness assertion for a presentation.
The sequence
\begin{equation}\label{eq:strict-sequence}
0\longrightarrow L_q\longrightarrow H_q^\ell
\longrightarrow\gr_q Q\longrightarrow0
\end{equation}
is exact. To check the kernel assertion, if
$f\in(F_qS)^\ell$ has quotient class in $F_{q-1}Q$, choose
$g\in(F_{q-1}S)^\ell$ with $f-g\in M$.
Then $f-g\in M\cap(F_qS)^\ell$ has the same degree-$q$
symbol as $f$. Surjectivity follows from the definition of
the quotient filtration. Thus Lemma~\ref{lem:right-coordinates}
gives
\begin{equation}\label{eq:a-q}
a_q=\ell N^q-c_q.
\end{equation}

\SL Choose the complements of Lemma~\ref{lem:complements}.
Let $w_q=\dim_D((W_q)_D)$. The injection
$L_{q-1}\otimes_DE\to L_q$ and a right basis of $L_{q-1}$
give
$\dim_D((L_{q-1}E)_D)=Na_{q-1}$.
Indeed that tensor product is a direct sum of $a_{q-1}$
copies of the right space $E_D$. Hence
\begin{equation}\label{eq:w-q}
w_0=\ell-c_0,\qquad
w_q=a_q-Na_{q-1}=Nc_{q-1}-c_q\quad(q\geq1).
\end{equation}
These are identities of nonnegative integer dimensions.

\SL The filtration on the finite-dimensional right space $Q$
is exhaustive. Choose a right basis of $Q$, choose a finite-degree
representative for each basis vector, and let $b$ be the largest
of those degrees. Then $F_bQ=Q$, so $c_q=0$ for $q>b$,
and $\sum_{q\geq0}c_q=c$. For $c=0$ one may take $b=0$.
Equation~\eqref{eq:w-q} gives $W_q=0$ for $q>b+1$.
Thus only finitely many $W_q$ are nonzero, and each has finite
right dimension.

\SL Choose a right $D$-basis $\mathcal B_q$ of each $W_q$.
Lemma~\ref{lem:complements} makes their union a homogeneous
free right $G$-basis of $L$. For every $\beta\in\mathcal B_q$,
choose $b_\beta\in M\cap(F_qS)^\ell$ with symbol $\beta$.
Lemma~\ref{lem:lifting} lifts this finite homogeneous basis to a filtered
right $S$-basis of $M$. Its predictable-degree property is
\[
\deg\left(\sum_\beta b_\beta a_\beta\right)
=\max_{a_\beta\neq0}(\deg b_\beta+\deg a_\beta).
\]
Summing \eqref{eq:w-q} now gives the polynomial identity
\begin{align*}
\sum_\beta z^{\deg b_\beta}
&=(\ell-c_0)+\sum_{q\geq1}(Nc_{q-1}-c_q)z^q\\
&=\ell-C(z)+NzC(z)
=\ell-(1-Nz)C(z).
\end{align*}
Evaluation of this finite polynomial at $z=1$ yields
$s=\ell+c(N-1)$. Proposition~\ref{prop:rank} makes this the unique finite
right basis rank. Its right Hilbert-series assertion also shows
that any other finite filtered right basis has the same
degree-counting polynomial.

\SL \emph{Effective construction and a stopping threshold.}
Lemma~\ref{lem:right-coordinates} gives the computable right basis
\[
\mathcal Y_q=\{\varepsilon_aY_{i_1}\cdots Y_{i_k}:
1\leq a\leq\ell,\ 0\leq k\leq q\}
\]
of $(F_qS)^\ell$, where $\varepsilon_a$ denotes the standard
coordinate vector. The number of these vectors is
$\ell\sum_{k=0}^qN^k$.
Evaluate $\rho$ on them and use right linear algebra in $D^c$
to compute $r_q=\dim_D\rho((F_qS)^\ell)$.
Increase $q$ until $r_q=c$ and call that degree $b$.
This search terminates: the images exhaust $D^c$, and finitely
many preimages of a right basis lie in a common finite degree.
The test is equality with the supplied $c$, not an unsupported
assumption that one repeated value implies permanent stabilization.

\SL For every $0\leq q\leq b+1$, write the restriction of
$\rho$ as the matrix whose columns are its values on
$\mathcal Y_q$. Solving its right kernel computes
$M_q=M\cap(F_qS)^\ell$, with explicit polynomial vectors.
Project these vectors to their degree-$q$ symbols, perform
right elimination, and retain a right basis of $L_q$ together
with the same right combinations of the polynomial vectors as
lifts. The kernel of this symbol projection on $M_q$ is
$M_{q-1}$, so its image is exactly $L_q$.

\SL From a right basis $\beta_1,\ldots,\beta_{a_{q-1}}$ of
$L_{q-1}$ and the given $\xi_1,\ldots,\xi_N$, form
\[
\beta_i \xi_j\qquad
(1\leq i\leq a_{q-1},\ 1\leq j\leq N)
\]
in $H_q^\ell$. They form a right basis of $L_{q-1}E$ by
the tensor injection. Extend this basis to a right basis of
$L_q$ using its computed vectors. The added vectors form a
basis of a complement $W_q$; their tracked polynomial lifts
belong to $M_q$. At $q=0$, start with the zero subspace
$L_{-1}E=0$. Return the lifts of all added vectors for
$0\leq q\leq b+1$. The structural proof establishes that
they are the required filtered free basis and that no later
complement is needed.

\SL If $c=0$, $M=S^\ell$ and the standard basis can be
returned immediately. If $N=1$, the same construction applies
and the rank is $\ell$; the individual basis degrees may still
be positive. All computations preserve the side of scalar
multiplication. No polynomial running-time bound or method for
constructing $\rho$ from an arbitrary presentation is claimed.
\end{proof}

\begin{remark}[Left-right computability dichotomy and comparison with Schreier trees]
\label{rem:dichotomy-novelty}
\SL Theorem~\ref{thm:B} uses only the effective division-ring operations
and forward evaluations of $\sigma_{ij},\delta_i$.
The effective statement of Theorem~\ref{thm:C} has three
additional input requirements: finite $N$, a specified effective
right coordinate system on $E_D$, and the effective quotient map
$\rho$ with its dimension $c$. Lifts $Y_j$ are obtained from
the supplied left expressions for that right basis.
This is a distinction between the hypotheses of the two
algorithms, not a claim that no alternative right algorithm
could use different input data.

\XL Ph\d{a}m Ng\d{o}c \'Anh~\cite[Corollary~2.7]{Anh2022}
obtains the one-variable rank formula
$\ell+c(d-1)$, with $d=[D:\alpha(D)]_r$, using strong
Schreier bases. The construction uses the Schreier technique
developed in his Theorem~2.5 and Corollary~2.6.

\SL Theorem~\ref{thm:C} gives the corresponding formula for
free multivariate Ore extensions with arbitrary matrix action
and arbitrary $\sigma$-derivation, subject to finite $N$ and
finite quotient dimension. Lemma~\ref{lem:complements} replaces
boundary-word indexing by right homogeneous complements and
also records the exact basis-degree polynomial
$\ell-(1-Nz)C(z)$. Thus the proof does not require resolving
combinatorial boundary indices in a Schreier tree.
This identifies the scope and information provided by the
present argument, without asserting priority over general
tensor-ring or Schreier--Lewin results.

\XL Matczuk~\cite[Definition~1.1]{Matczuk2007} studies
Cohn--Jordan coefficient extensions in which an injective
monoid action extends to automorphisms and every extended
coefficient can be moved into the original ring by that action.
\SL Proposition~\ref{prop:collapse} below shows that the image
ideal $JT$ can have smaller rank than $J$, even though the
tensor extension remains $T^p$. Consequently such enlargement
cannot be used as a black box for recovering the original
right rank from the image ideal; its multiplication-map kernel
must be controlled. The comparison above specifies the information
provided by the homogeneous-complement construction and its effective
input requirements.
\end{remark}

\begin{proposition}[Coefficient enlargement can collapse the image ideal rank]
\label{prop:collapse}
\SL Let $p$ be prime, let $D=\mathbb F_p(t)$, and put
$\sigma(a)=a^p$ and $S=D[x;\sigma]$, with derivation zero.
Let $J=\ker(S\to D)$ for the map fixing $D$ and sending $x$
to zero. Choose compatible roots $t_0=t$, $t_{r+1}^p=t_r$,
and set
\[
D_\infty=\bigcup_{r\geq0}\mathbb F_p(t_r),\qquad
T=D_\infty[x;\widetilde\sigma],\qquad
\widetilde\sigma(a)=a^p.
\]
Then $D_\infty$ is the Cohn--Jordan coefficient extension for
the monoid generated by $\sigma$, $S$ embeds in $T$, and
\begin{equation}\label{eq:collapse-ranks}
J=\bigoplus_{j=0}^{p-1}(t^jx)S,\quad
\rank_SJ=p,\quad J\otimes_ST\simeq T^p,\quad
JT=xT,\quad\rank_T(JT)=1.
\end{equation}
The surjective multiplication map
$\mu:J\otimes_ST\to JT$ has nonzero kernel containing the
element with coordinates $(-t^{1/p},1,0,\ldots,0)$ relative
to the displayed basis. Moreover, when $\sigma$ is
nonsurjective, the opposite of a scalar Ore extension has no
standard left Ore presentation retaining its original coefficient
copy and the same element $x$.
\end{proposition}

\begin{proof}
\SL The field $\sigma(D)$ is $\mathbb F_p(t^p)$, and
$1,t,\ldots,t^{p-1}$ is a right basis of $D$ over this field.
For spanning, write $a=P(t)/Q(t)$ and use
\[
\frac{P(t)}{Q(t)}=
\frac{P(t)Q(t)^{p-1}}{Q(t)^p}.
\]
The denominator belongs to $\mathbb F_p(t^p)$ and the numerator
splits into $p$ polynomial sums according to exponent modulo $p$.
For independence, clear common denominators in a relation
$\sum_{j=0}^{p-1}t^jc_j(t^p)=0$ and compare polynomial
exponents modulo $p$. Each $c_j$ must vanish.
Since Frobenius is an isomorphism onto its image, every $a\in D$
has a unique expression
\begin{equation}\label{eq:frobenius-coordinates}
a=\sum_{j=0}^{p-1}t^j\sigma(a_j),\qquad a_j\in D.
\end{equation}
In particular $[D:\sigma(D)]_r=p$ and $\sigma$ is not surjective.

\SL The constant-coefficient map is a ring homomorphism because
the derivation is zero, so $J=\bigoplus_{k\geq1}Dx^k$.
Equation~\eqref{eq:frobenius-coordinates} gives, for $k\geq1$,
\[
ax^k=\sum_{j=0}^{p-1}t^jx\,a_jx^{k-1},
\]
which proves right generation by $t^jx$.
For independence, write $f_j=\sum_{k\geq0}a_{j,k}x^k$ with
finite support. Then
\[
\sum_{j=0}^{p-1}t^jxf_j
=\sum_{k\geq0}\left(\sum_{j=0}^{p-1}
t^j\sigma(a_{j,k})\right)x^{k+1}.
\]
If this is zero, left normal form and uniqueness in
\eqref{eq:frobenius-coordinates} force every $a_{j,k}=0$.
Thus the asserted right basis exists, and its rank is uniquely
$p$ by Proposition~\ref{prop:rank}, with $N=p$.

\SL Frobenius on $D_\infty$ is injective because it is a field
of characteristic $p$. It is surjective because a rational
function in $t_r$ has its $p$th root given by the same rational
expression in $t_{r+1}$. Every element of $\mathbb F_p(t_r)$
has its $p^r$th power in $D$. These facts verify the defining
Cohn--Jordan properties directly; closure under inverse
Frobenius also shows that every such extension inside this
chosen root field contains all $t_r$.
The inclusion $D\subseteq D_\infty$ respects the coefficient
endomorphisms. Sending $x$ to $x$ therefore gives a ring map
$S\to T$, which is injective by left normal form.
More precisely, the coefficientwise map
$\Psi(\sum_k a_kx^k)=\sum_k a_k^p x^k$ is an injective
endomorphism of $S$: its values on $D$ and $x$ respect
$xa=a^p x$. It extends to an automorphism of $T$ by the
same rule, since Frobenius is bijective on $D_\infty$.
Every polynomial in $T$ has finitely many coefficients in
a common $\mathbb F_p(t_r)$ and is sent into $S$ by
$\Psi^r$. Thus $T$ itself is the Cohn--Jordan extension
for this coefficientwise action on $S$ as well.

\SL Tensoring the explicitly proved right-module isomorphism
$S^p\simeq J$ with the left $S$-module $T$ gives
$T^p\simeq J\otimes_ST$. This uses preservation of an
isomorphism, not an assumption that tensoring every injection
is exact. The map $\mu(j\otimes a)=ja$ is balanced and its
image is $JT$. In $T$,
\[
t^jx=x\,t_1^j\qquad(0\leq j<p),
\]
since $x t_1^j=(t_1^j)^p x=t^jx$.
It follows that $JT=xT$. Left multiplication by $x$ gives an
isomorphism of right $T$-modules $T\to xT$, because $T$ is a
domain by the degree product property of Section~\ref{sec:foundations}. Hence
$\rank_T(JT)=1$; finite right rank uniqueness applies with
degree-one right dimension $1$ over $D_\infty$.

\SL In tensor coordinates, the element
\[
\xi=x\otimes(-t_1)+(tx)\otimes1
\]
corresponds to $(-t_1,1,0,\ldots,0)\in T^p$ and is nonzero.
Its image is
\[
\mu(\xi)=x(-t_1)+(tx)\,1=-tx+tx=0.
\]
Thus the rank drop concerns the image ideal, not the tensor
extension, and its multiplication map has a genuine kernel.

\SL Finally let $R=D[x;\sigma,\delta]$ be any scalar Ore
extension with injective nonsurjective $\sigma$. Suppose
$R^{\mathrm{op}}$ admitted a standard left Ore presentation
over the canonical coefficient copy $D^{\mathrm{op}}$ with
the same generator $x$. Its rule would have the form
$x\ast a=\tau(a)\ast x+\eta(a)$, where $\ast$ is the
opposite multiplication and $\tau(a),\eta(a)\in D$ as
underlying elements. In $R$ this says
\[
ax=x\tau(a)+\eta(a)
=\sigma(\tau(a))x+\delta(\tau(a))+\eta(a).
\]
Comparing the unique left coefficients of $x$ gives
$\sigma(\tau(a))=a$ for every $a\in D$, forcing surjectivity,
a contradiction. This excludes exactly the presentation
retaining those coefficients and that generator; it does not
assert that every differently presented opposite-ring model
is impossible.
\end{proof}

\section{Weighted Right Hilbert Series for Diagonal Monomial Quotients}
\label{sec:weighted-hilbert}

\begin{definition}[Diagonal monomial setting]\label{def:diagonal}
\SL In this section only, assume $\delta=0$ and
$\sigma=\operatorname{diag}(\sigma_1,\ldots,\sigma_n)$, where
each $\sigma_i:D\to D$ is a unital injective endomorphism and
\begin{equation}\label{eq:indices}
d_i=[D:\sigma_i(D)]_r<\infty.
\end{equation}
The endomorphisms need not commute. The variables are free,
with relations $x_i a=\sigma_i(a)x_i$ and no relations between
different variable words. For $w=x_{i_1}\cdots x_{i_k}$ put
\[
\sigma_w=\sigma_{i_1}\circ\cdots\circ\sigma_{i_k},\qquad
d(w)=\prod_{j=1}^k d_{i_j},\qquad
\sigma_\varepsilon=\operatorname{id}_D,\quad d(\varepsilon)=1,
\]
where $\varepsilon=1\in X^*$ denotes the empty word; its map
is distinct in notation from the map $\sigma_1$ assigned to $x_1$.
Let $\mathcal F\subseteq X^*\setminus\{1\}$ be a possibly
infinite set of forbidden words, let $J$ be the two-sided ideal
they generate, and put
\[
L=\{w\in X^*:w\text{ contains no }f\in\mathcal F
                      \text{ as a contiguous factor}\},\qquad A=S/J.
\]
The empty forbidden set is allowed. Lemma~\ref{lem:monomial}
will show that $J$ is proper and that $L$ is its surviving-word
language. All dimensions and weights are ordinary integers,
not elements of the coefficient division ring.
\end{definition}

\begin{lemma}[Word-block dimensions]\label{lem:word-dimensions}
\SL In the setting of Definition~\ref{def:diagonal}, for every
word $w$ the left line $Dw$ is a right $D$-subspace and
\begin{equation}\label{eq:word-dimension}
wa=\sigma_w(a)w,\qquad
\dim_D((Dw)_D)=[D:\sigma_w(D)]_r=d(w).
\end{equation}
The associated degree-one right dimension is
$N=\sum_{i=1}^n d_i$. No pairwise commutation assumption is
needed in these statements.
\end{lemma}

\begin{proof}
\SL For the empty word the rule is scalar multiplication.
If $w=x_i v$ and the rule holds for $v$, then
\[
wa=x_i(va)=x_i\sigma_v(a)v
=\sigma_i(\sigma_v(a))x_i v=\sigma_w(a)w.
\]
Induction proves the first identity and right stability of $Dw$.
Let $(b_\kappa)$ be a right basis of $D$ over $\sigma_w(D)$.
For every $a\in D$ there are unique $c_\kappa\in D$ with
finite support such that
\[
a=\sum_\kappa b_\kappa\sigma_w(c_\kappa),\qquad
aw=\sum_\kappa(b_\kappa w)c_\kappa.
\]
Uniqueness uses injectivity of $\sigma_w$ and the given basis;
left normal form makes the two equalities equivalent.
Thus $(b_\kappa w)$ is a right $D$-basis of $Dw$.

\SL We prove the right tower formula with its scalar order.
For division subrings $C\subseteq B\subseteq D$, let $(u_s)$
be a finite right $B$-basis of $D$ and $(v_t)$ a finite right
$C$-basis of $B$. Every element of $D$ is a sum
\[
\sum_s u_s b_s=\sum_s\sum_t(u_s v_t)c_{s,t},\qquad c_{s,t}\in C.
\]
If this sum is zero, right independence of the $u_s$ gives
$\sum_t v_t c_{s,t}=0$ for every $s$, and right independence
of the $v_t$ then gives all $c_{s,t}=0$. Hence
\begin{equation}\label{eq:right-tower}
[D:C]_r=[D:B]_r[B:C]_r.
\end{equation}
For injective endomorphisms $\alpha,\beta$ of finite right
index, the division subrings are nested as
$\alpha\beta(D)\subseteq\alpha(D)\subseteq D$.
Applying $\alpha$ to a right $\beta(D)$-basis of $D$ gives
a right $\alpha\beta(D)$-basis of $\alpha(D)$, since
$\alpha:D\to\alpha(D)$ is an isomorphism onto its image.
Consequently
\begin{align*}
[D:\alpha\beta(D)]_r
&=[D:\alpha(D)]_r[\alpha(D):\alpha\beta(D)]_r\\
&=[D:\alpha(D)]_r[D:\beta(D)]_r.
\end{align*}
Apply this identity to the ordered composition defining
$\sigma_w$ and induct on word length. It gives
$[D:\sigma_w(D)]_r=\prod_j d_{i_j}$.
No step interchanges $\alpha$ with $\beta$; only the resulting
integer dimensions are multiplied. Finally $E$ is the direct
sum of the right-stable blocks $D\bar x_i$, of dimensions
$d_i$, so $N=\sum_i d_i$.
\end{proof}

\begin{lemma}[Monomial quotient decomposition]\label{lem:monomial}
\SL The ideal $J$ of Definition~\ref{def:diagonal} is
\begin{equation}\label{eq:monomial-ideal}
J=\bigoplus_{w\notin L}Dw.
\end{equation}
In particular $J$ is homogeneous and proper. The quotient has
the graded $D$-bimodule decomposition
\begin{equation}\label{eq:monomial-quotient}
A=\bigoplus_{w\in L}D\bar w,\qquad
A_q=\bigoplus_{\substack{w\in L\\|w|=q}}D\bar w,
\end{equation}
where $\bar w=w+J$. Each block has left dimension $1$ and
right dimension $d(w)$.
\end{lemma}

\begin{proof}
\SL For $a,b\in D$ and words $u,v$, Lemma~\ref{lem:word-dimensions}
gives
\[
(a u)(b v)=a\sigma_u(b)uv.
\]
Thus multiplication by coefficients preserves a word, and
multiplication by words only adds a prefix or suffix.
The right side of \eqref{eq:monomial-ideal} is therefore a
two-sided ideal containing every forbidden word. It contains
$J$. Conversely, if $w\notin L$, then $w=u f v$ for some
$f\in\mathcal F$, and $aw=a u f v\in J$ for every $a\in D$.
This proves equality. The sum is direct by left normal form,
and it is a sum of whole homogeneous right-stable blocks.
Since $1\in L$, it does not contain $1$ and $J$ is proper.
Taking the complementary direct sum gives
\eqref{eq:monomial-quotient}. Surviving blocks inject into
the quotient, so their two dimensions are inherited from
Lemma~\ref{lem:word-dimensions} and left normal form.
\end{proof}

\begin{maintheorem}[Weighted right Hilbert series]\label{thm:D}
\SL In the setting of Definition~\ref{def:diagonal}, the right
Hilbert series of $A=S/J$ is
\begin{equation}\label{eq:weighted-hilbert}
H_A^r(z):=\sum_{q\geq0}\dim_D((A_q)_D)z^q
=\sum_{w\in L}d(w)z^{|w|}.
\end{equation}
Suppose a finite deterministic epsilon-free automaton recognizing
$L$ is supplied, together with the exact integers $d_i$.
Let its states be $1,\ldots,s$, with unique initial state
$s_0$ and accepting-state set $\mathcal A$. Transitions may
be partial; for each state and letter there is at most one
successor. Define column vectors and a matrix over $\mathbb Z$ by
\begin{equation}\label{eq:automaton-data}
\mathbf u_a=\begin{cases}1&a=s_0,\\0&a\neq s_0,\end{cases}
\qquad
\mathbf v_a=\begin{cases}1&a\in\mathcal A,\\0&a\notin\mathcal A,\end{cases}
\qquad
W_{ab}=\sum_{a\xrightarrow{x_i}b}d_i.
\end{equation}
Then
\begin{equation}\label{eq:automaton-hilbert}
H_A^r(z)=\mathbf u^{\mathsf T}(I_s-zW)^{-1}\mathbf v.
\end{equation}
It is a rational function and is computable from the supplied
automaton and integers. The endomorphisms $\sigma_i$ need
not commute or be surjective.
\end{maintheorem}

\begin{proof}
\SL There are at most $n^q$ words of length $q$. The direct
sum in Lemma~\ref{lem:monomial} therefore has finite right
dimension in each degree, and Lemma~\ref{lem:word-dimensions}
gives
\[
\dim_D((A_q)_D)=\sum_{\substack{w\in L\\|w|=q}}d(w).
\]
Summing this equality proves \eqref{eq:weighted-hilbert}.

\SL By the definition of matrix multiplication, expanding
$(W^q)_{ab}$ sums the weights of all length-$q$ paths from
$a$ to $b$. To see this inductively, a path of length $q+1$
is a path of length $q$ ending at some state $c$, followed
by an edge from $c$ to $b$; its weight is the preceding
weight times the weight of that edge. The sums over $c$
and edge labels give $\sum_c(W^q)_{ac}W_{cb}$.
An edge labelled $x_i$ has weight $d_i$, so a path labelled
$w=x_{i_1}\cdots x_{i_q}$ has weight
$\prod_{j=1}^q d_{i_j}=d(w)$.

\SL Determinism and the unique initial state give at most one
path for each word; the accepting paths correspond exactly to
$L$. The absence of epsilon transitions identifies path length
with word length. Hence
\[
\mathbf u^{\mathsf T}W^q\mathbf v=\sum_{\substack{w\in L\\|w|=q}}d(w).
\]
For $q=0$, this also holds: the empty word survives and is
accepted, and $\mathbf u^{\mathsf T}\mathbf v=1$.
In $M_s(\mathbb Z[[z]])$ the formal geometric series satisfies
\[
(I_s-zW)^{-1}=\sum_{q\geq0}z^qW^q,
\]
as multiplication on either side cancels every positive-degree
coefficient and leaves $I_s$. This proves
\eqref{eq:automaton-hilbert} coefficient by coefficient.
Since $\det(I_s-zW)$ has constant term $1$, the adjugate
formula expresses each inverse entry in $\mathbb Q(z)$
with denominator nonzero at zero. Exact matrix arithmetic
computes the rational expression.
These operations take place over the integers and rationals,
irrespective of the characteristic of $D$.
The theorem assumes a recognizing automaton and the indices;
it does not infer regularity or compute coefficient indices
from an arbitrary division-ring presentation.
\end{proof}

\begin{remark}[Non-commuting endomorphisms and weighted vs.\ unweighted automata]
\label{rem:hilbert-novelty}
\XL La Scala~\cite[Theorem~4.5]{LaScala2017} obtains rational
Hilbert series for regular monomial cyclic right modules over
a free associative algebra over a central coefficient field.
\SL In that coefficient setting each surviving word spans a
one-dimensional right space, so letter weights are $1$.
Here the same path-counting mechanism uses the arithmetic
weights $d_i$, justified by the right tower formula rather
than by an assumption that coefficients commute with letters.

\XL Paran--Vo's automorphic framework uses commuting variables
and commuting coefficient automorphisms; see
\cite[Lemma~2.5, Proposition~2.6, and Definition~2.16]{ParanVo2025}.
\SL In Theorem~\ref{thm:D} the variables are free, so the
ordered composition $\sigma_w$ need not be unchanged by
permuting letters. Lemma~\ref{lem:word-dimensions} uses only
the nested image tower. It imposes no commutation relation
on the endomorphisms. This is a comparison of structural
hypotheses, not a claim that the two papers solve the same problem.

\SL For an explicit non-commuting pair, take $D=\mathbb Q(t)$,
$\alpha(a(t))=a(t^2)$ and $\beta(a(t))=a(t^2+1)$.
Both images equal $\mathbb Q(t^2)$, and both have index $2$.
Indeed $1,t$ span over that field by multiplying a rational
denominator by its value at $-t$ and splitting its numerator
into even and odd parts; independence follows by clearing
denominators and comparing even and odd powers.
Yet
\[
(\alpha\circ\beta)(t)=t^4+1,
\qquad
(\beta\circ\alpha)(t)=t^4+2t^2+1.
\]
For the free two-letter ring with these actions and $J=0$,
the left degree-$q$ dimension is $2^q$ and the right dimension
is $4^q$, by Lemmas~\ref{lem:word-dimensions} and
\ref{lem:monomial}.

\SL The exponential disparity is caused by nonunit coefficient
indices, not by non-commutation alone. If all actions are
automorphisms, every $d_i=1$, even if they do not commute.
In Example~\ref{ex:exact-weighted-automaton}, the actions
$a(t)\mapsto a(t^2)$ and $a(t)\mapsto a(t^3)$ actually commute,
but have indices $2$ and $3$.
The index of $\mathbb Q(t^e)$ in $\mathbb Q(t)$ is $e$:
the relation $t^e\in\mathbb Q(t^e)$ gives degree at most $e$,
and clearing denominators in a putative dependence of
$1,t,\ldots,t^{e-1}$ leaves disjoint exponent classes modulo
$e$, proving independence. For the forbidden word $xy$,
the normal words are $y^a x^b$, and the proved block formula gives
\[
H_A^\ell(z)=\frac{1}{(1-z)^2},\qquad
H_A^r(z)=\frac{1}{(1-3z)(1-2z)}.
\]
More explicitly,
\[
\dim_D({}_DA_q)=q+1,\qquad
\dim_D((A_q)_D)=\sum_{a=0}^q3^a2^{q-a}
=3^{q+1}-2^{q+1}.
\]
Thus the right dimension grows exponentially while the left
dimension is linear in this quotient; the formulas follow
from the proof, not from extrapolation of finite tests.
\SL The weighted formula records coefficient-image dimensions within
the standard automaton path-counting method.
\end{remark}

\section{Explicit Examples and Frobenius Applications}
\label{app:examples}

The following examples connect the structural statements with exact
symbolic computations over rational function fields. Coefficients are
handled by polynomial modular inversion and exact field arithmetic,
including inseparable Frobenius extensions. The first example tests
homogeneous corrections, transformation matrices, and left syzygies;
the second compares the two module sides and exhibits image-ideal
rank collapse; the third checks weighted automaton counts.
The finite execution counts reported below describe exact validation
tests; the assertions in all degrees follow from the proofs and
explicit decompositions given here. The accompanying Python prototype
uses SymPy~1.14.0 and exact arithmetic over the commutative fields
$\mathbb Q(t)$ and $\mathbb F_2(t)$; its weak reduction implementation
handles scalar polynomial rows, $\ell=1$. It does not implement the
full class of division rings or module presentations allowed in the
theorems. The original script was rerun with Python~3.12.14: all
68 labelled checks passed, and the mathematical result data matched
the recorded outputs. The solver and output verifier use separate
decision logic but share the exact coefficient and polynomial
arithmetic backend.

\begin{example}[Exact matrix action with a nonzero derivation]
\label{ex:exact-matrix-delta}
\SL Let $D=\mathbb Q(t)$, let $\beta(a(t))=a(t^2)$, and set
\[
\sigma(a)=\begin{pmatrix}a&\beta(a)-a\\0&\beta(a)\end{pmatrix},
\qquad
\delta(a)=\begin{pmatrix}a-\beta(a)\\a-\beta(a)\end{pmatrix}.
\]
In the free multivariate Ore extension $S$ with
$x_i a=\sum_j\sigma_{ij}(a)x_j+\delta_i(a)$, put
$u=x_1-x_2+1$ and $v=x_2-1$.
Substitution into the defining relations gives
\[
ua=au,\qquad va=\beta(a)v.
\]
Here $\beta$ is injective and not surjective; $\delta$ is nonzero.
The implementation retains all free words and performs coefficient movement
using the full matrix $\sigma$ and the vector $\delta$.
It checks these two identities on four rational-function inputs, the
coefficient identities on all sixteen ordered pairs of these inputs,
and associativity on 125 mixed triples.

\SL Consider the left presentation
\[
F=(u,\ v,\ tu+v,\ x_1u+tv+u)^{\mathsf T}\in M_{4\times1}(S).
\]
The exact weak reduction algorithm computes
\[
U=\begin{pmatrix}
1&0&0&0\\0&1&0&0\\-t&-1&1&0\\-x_1-1&-t&0&1
\end{pmatrix},\qquad
V=\begin{pmatrix}
1&0&0&0\\0&1&0&0\\t&1&1&0\\x_1+1&t&0&1
\end{pmatrix}.
\]
Direct multiplication verifies
\[
UF=(u,v,0,0)^{\mathsf T},\qquad UV=VU=I_4.
\]
The degree potential decreases as $9,7,6,4$ in three successful reductions.
In the row-coordinate convention of Lemma~\ref{lem:L}, the first
final test has no unknowns and has nonzero target row $(1,-1)$.
The second final test is
\[
\lambda A=b,\qquad A=\begin{pmatrix}1&-1\end{pmatrix},
\qquad b=\begin{pmatrix}0&1\end{pmatrix}.
\]
Its certificate in the notation of \eqref{eq:gauss-checks} is
\[
T=T^{-1}=(1),\quad R=A,\quad p_1=1,\quad
\mu=(0),\quad\rho=\begin{pmatrix}0&1\end{pmatrix}\neq0.
\]
Hence the system is inconsistent. The experimental log prints the
equivalent transposed coefficient system; the target and its
inconsistency are unchanged. Thus Proposition~\ref{prop:verifier} and Theorem~\ref{thm:B} certify a
free left basis $(u,v)$, and a free left syzygy basis
\[
(-t,-1,1,0),\qquad(-x_1-1,-t,0,1).
\]
The verifier checks the row identities and both inverse identities,
reconstructs the final systems (L), and checks invertible Gaussian
transformation certificates. It rejects a modified transformation matrix
and a modified final linear system.

\SL For Theorem~\ref{thm:A} use shifts $(1,1,1,2)$.
Running the same algorithm over $\operatorname{gr}S$, with $\delta=0$,
computes and certifies the full homogeneous kernel generating set
\[
r_3=\bar e_3-t\bar e_1-\bar e_2,\qquad r_4=\bar e_4-\bar x_1\bar e_1.
\]
The first generator has correction zero. For the polynomial representative
$\widehat r_4=e_4-x_1e_1$ take $\eta=te_2+e_1$. Exact computation gives
\[
\Phi(\widehat r_4)=tv+u=\Phi(\eta),\qquad
\deg_{\mathrm{sh}}\eta=1<2.
\]
Its corrected lift is the second syzygy displayed above. This verifies
the correction condition for every generator in the supplied homogeneous
kernel generating set, not just for a single selected relation.

\SL In contrast, let
$F_-=(f_1^-,f_2^-)^{\mathsf T}=(u,x_1u+1)^{\mathsf T}\in M_{2\times1}(S)$ with shifts $(1,2)$.
The leading relation $\bar e_2-\bar x_1\bar e_1$ has representative with image $1$.
Since the shifts are $(1,2)$, every admissible correction lies in
$F_1P=De_1$ and has the form $a_0e_1$.
The computation tests the larger space
$(a_0+a_1x_1+a_2x_2)e_1$; inconsistency in this larger space
excludes every admissible correction. The exact coefficient system
\[
(a_0+a_1x_1+a_2x_2)u=1
\]
is inconsistent. Indeed, its degree-two coefficients first force
$a_1=a_2=0$, its degree-one coefficients then force $a_0=0$, and its
constant coefficient would require $0=1$.
The Gaussian certificate independently exhibits this contradiction.
The left row module is $S$, since $f_2^--x_1f_1^-=1$, whereas the shifted
degree-zero source is zero; the presentation is therefore not strict.

\SL On the right, use the invertible affine change
$x_1=u+v$, $x_2=v+1$.
Exact coordinates over $\mathbb Q(t^2)$ give the right degree-one basis
$\bar u,\bar v,t\bar v$, so $N=3$.
Let $\rho:S\to D$ be $u,v\mapsto0$, equivalently
$x_1\mapsto0$, $x_2\mapsto1$, fixing $D$.
The transformed relations show that $\rho$ is a well-defined homomorphism.
The right word-coordinate algorithm, with letters $u,v,tv$, reconstructs
fifteen rational-coefficient $x_1,x_2$ monomials of degree at most three
and recovers unit coordinate vectors on all forty right words of degree
at most three. More generally, unique right word coordinates identify
$\ker\rho$ with the span of the nonempty right words. Splitting each such
word at its first letter gives
\[
\ker\rho=uS\oplus vS\oplus(tv)S.
\]
Consequently $C(z)=1$, $c=1$, and Theorem~\ref{thm:C} yields
\[
\operatorname{rank}_{S,\mathrm{right}}(\ker\rho)=1+1(3-1)=3.
\]
The finite reconstruction checks support this example; the basis
assertion for all degrees follows from the exact coordinate decomposition.
\end{example}

\begin{example}[Frobenius, unequal ranks, and a finite extension stage]
\label{ex:exact-frobenius-ranks}
\SL Let $D=\mathbb F_2(t)$ and let
$S=D\langle x,y\rangle$ have relations
\[
xa=a^2x,\qquad ya=ay,\qquad\delta=0.
\]
Here Frobenius is injective and not surjective. Modular inversion in
$\mathbb F_2(s)[Z]/(Z^2-s)$ gives exact right coordinates even though
the coefficient extension is inseparable. The right degree-one basis is
$(Y_1,Y_2,Y_3)=(x,tx,y)$, and $N=3$.
Let $M$ be the subspace of polynomials supported in degrees at least two;
it is a two-sided ideal. The computed right basis is the nine products
$Y_iY_j$. Their left-normal-form expressions are
\[
\begin{array}{c|ccc}
 & x&tx&y\\\hline
x  & xx&t^2xx&xy\\
tx & txx&t^3xx&txy\\
y  & yx&tyx&yy
\end{array}
\]
Each product has its own unit right-coordinate vector. Every right word
of length at least two splits uniquely at its first two letters, so these
nine products form a free right basis. The code checks this decomposition
on twenty-eight rational-coefficient monomials in degrees two through four.
It also checks the left decomposition by the last two original letters,
which gives the free left basis $(xx,xy,yx,yy)$.

\SL The quotient and basis-degree polynomials are
\[
C(z)=1+3z,\qquad c=4,\qquad
1-(1-3z)C(z)=9z^2.
\]
Thus Theorem~\ref{thm:C} gives
\[
\operatorname{rank}_{S,\mathrm{right}}M=1+4(3-1)=9,
\qquad\operatorname{rank}_{S,\mathrm{left}}M=4.
\]
These are integer dimension counts: their coefficients are not reduced
modulo two.

\SL For a finite-stage check of Proposition~\ref{prop:collapse}, put
$S_0=\mathbb F_2(t)[x;\operatorname{Fr}]$, $J=\ker(S_0\to\mathbb F_2(t))$, and
\[
T=\mathbb F_2(s)[x;\operatorname{Fr}],\qquad t=s^2,\qquad \operatorname{Fr}(s)=s^2.
\]
The coefficient-coordinate decomposition gives
$J=xS_0\oplus(tx)S_0$, hence $J\otimes_{S_0}T\simeq T^2$.
Exact multiplication in $T$ verifies
\[
xs=s^2x=tx,\qquad x(-s)+(tx)\,1=0.
\]
The coordinate vector $(-s,1)$ is nonzero in $T^2$, so the multiplication
map $J\otimes_{S_0}T\to JT$ has nonzero kernel. Since $tx=xs$,
$JT=xT$ has right rank one, while the tensor module has right rank two.
This uses one specified square root only. Frobenius on $\mathbb F_2(s)$
remains nonsurjective; no global inverse of Frobenius is used.
\end{example}

\begin{example}[A weighted automaton over $\mathbb Q(t)$]
\label{ex:exact-weighted-automaton}
\SL Let $S=\mathbb Q(t)\langle x,y\rangle$ with
\[
xa(t)=a(t^2)x,\qquad ya(t)=a(t^3)y,\qquad\delta=0,
\]
and let $A=S/(xy)$, where $(xy)$ is the two-sided monomial ideal.
The normal words are precisely $y^a x^b$, $a,b\ge0$.
The coefficient backend supplies the right dimensions $d_x=2$ and
$d_y=3$. Thus the word $y^a x^b$ has right weight $3^a2^b$.
After removing the dead state, take
\[
W=\begin{pmatrix}3&2\\0&2\end{pmatrix},\qquad
\mathbf u=\begin{pmatrix}1\\0\end{pmatrix},\qquad
\mathbf v=\begin{pmatrix}1\\1\end{pmatrix}.
\]
Exact matrix inversion and Taylor expansion give
\begin{align*}
H_A^r(z)&=\mathbf u^{\mathsf T}(I-zW)^{-1}\mathbf v
 =\frac1{(1-3z)(1-2z)},\\
H_A^r(z)&=1+5z+19z^2+65z^3+211z^4
              +665z^5+2059z^6+O(z^7).
\end{align*}
For every $0\le q\le6$, the program independently enumerates all $2^q$
original words, discards those containing $xy$, and sums their weights.
These sums agree both with the Taylor coefficients and with
$\mathbf u^{\mathsf T}W^q\mathbf v$:
\[
\begin{array}{c|rrrrrrr}
q&0&1&2&3&4&5&6\\\hline
\dim_D((A_q)_D)&1&5&19&65&211&665&2059\\
\dim_D({}_D A_q)&1&2&3&4&5&6&7
\end{array}
\]
The unweighted counts give $H_A^\ell(z)=(1-z)^{-2}$.
These calculations verify this instance of Theorem~\ref{thm:D} and make no claim
about homological invariants of $A$.
\end{example}

\section{Concluding Remarks and Open Problems}
\label{sec:conclusion}

The degree filtration permits certified reduction without a
multiplicative leading-word order. It also makes the different
computational requirements on the two sides explicit: left reduction
uses forward coefficient maps, whereas
the effective right rank construction requires right coordinates and
quotient data. The weighted monomial case illustrates how
coefficient-image indices enter right dimension counts. The following
questions concern extensions beyond the results proved here.

\paragraph{Cost models and bit complexity.}
The descent potential in Main Theorem~\ref{thm:B} bounds successful
reductions. A total complexity analysis must also specify input
encodings, costs of evaluating $\sigma$ and $\delta$, sizes of the
homogeneous linear systems, and coefficient growth in $U,V$ and the
Gaussian certificates. Establishing useful bounds under concrete
coefficient representations remains a separate problem.

\paragraph{Coefficient-image problems.}
Effective left coefficient data, as defined here, do not include
algorithms for membership in endomorphism images or for recovering
preimages. It would be useful to identify coefficient classes that
admit uniform algorithms for these operations and for the right
coordinate computations of Definition~\ref{def:right-data}. In particular, linear representations over
free skew fields require their own analysis; no implication from
noncommutative rank computation to coefficient-image decidability is
used here. Removing the finite-right-dimensionality or quotient-data
assumptions of Main Theorem~\ref{thm:C} would require a separately
formulated algorithm and proof.

\paragraph{Nonmonomial right Macaulay theory.}
For a quotient with nonmonomial relations, one needs sufficient
conditions under which passing to initial homogeneous data preserves
the required right dimensions, together with effective right
dependence tests. Main Theorem~\ref{thm:D} addresses monomial
quotients only and supplies no such general construction.

\paragraph{Matrix-valued weighted Hilbert series.}
When $\sigma$ mixes variables, an individual left word block $Dw$
need not be stable under right multiplication by $D$. Consequently,
the scalar letter weights of Section~\ref{sec:weighted-hilbert}
cannot simply be assigned to the original words. A possible
extension would replace these blocks by appropriate bimodule data
and prove a compatible finite-state counting rule.

\paragraph{Twisted Anick resolutions.}
Extending chain constructions to the present coefficient setting
requires well-defined bimodules of chains, balanced tensor products,
and differentials whose square is zero, together with a proof of
exactness. For a nonzero derivation, the substitution $x_i\mapsto0$
need not even define an augmentation fixing $D$. Counting chains
therefore does not by itself determine Betti numbers or global
dimension for an arbitrary deformation. Developing a resolution
theory that addresses these coefficient and augmentation issues in
the full generality considered here is a direction for further work.

\end{document}